\documentclass[11pt]{amsart}

\usepackage[utf8]{inputenc}
\usepackage{amssymb,enumitem}
\usepackage[margin=1.1in]{geometry}
\usepackage[colorlinks=true,linkcolor=blue,citecolor=blue,urlcolor=blue]{hyperref}

\usepackage{xcolor,tikz,placeins}
\usetikzlibrary{arrows.meta,patterns}

\newtheorem{theorem}{Theorem}[section]
\newtheorem{lemma}[theorem]{Lemma}
\newtheorem{proposition}[theorem]{Proposition}
\newtheorem{corollary}[theorem]{Corollary}
\newtheorem{maintheorem}{Theorem}

\theoremstyle{definition}
\newtheorem{definition}[theorem]{Definition}
\newtheorem{remark}[theorem]{Remark}
\numberwithin{equation}{section}

\newcommand{\R}{\mathbb{R}}
\newcommand{\HH}{\mathbb{H}}
\newcommand{\Sp}{\mathbb{S}}
\newcommand{\Q}{\mathbb{Q}}
\newcommand{\ip}[2]{\langle #1,#2\rangle}
\newcommand{\Scal}{\mathrm{Scal}}
\newcommand{\Id}{\mathrm{Id}}
\newcommand{\tr}{\operatorname{tr}}
\newcommand{\Hess}{\operatorname{Hess}}
\newcommand{\Ric}{\operatorname{Ric}}
\newcommand{\inter}{\operatorname{int}}
\newcommand{\dt}{\partial_t}

\title[Hypersurfaces of Constant Scalar Curvature]{Hypersurfaces of Constant Scalar Curvature in Spherical and Hyperbolic Products}
\author{Hil{\'a}rio Alencar}
\address{CPMAT -- Instituto de Matem{\'a}tica, Universidade Federal de Alagoas, 57072-900, Macei{\'o}, AL, Brazil}
\email{hilario@mat.ufal.br}
\author{M\'arcio Batista}
\address{CPMAT -- Instituto de Matem{\'a}tica, Universidade Federal de Alagoas, 57072-900, Macei{\'o}, AL, Brazil}
\email{mhbs@mat.ufal.br}
\date{\today}
\hypersetup{pdftitle={Immersed fillings in generalized cylinders and rigidity of hypersurfaces with constant scalar and higher-order curvature},pdfauthor={Hilario Alencar and Marcio Batista}}

\begin{document}

\begin{abstract}
We investigate closed, connected, immersed hypersurfaces of constant scalar curvature in $\HH^n\times\R$ and in $\Sp^n\times\R$. We prove that they are embedded rotational spheres whose induced metrics have constant sectional curvature, provided that in the spherical case the horizontal projection lies in  a closed hemisphere. In the proof, we use a theorem for compact immersed fillings in generalized cylinders. The positive definiteness of the first Newton transformation suffices over any
Riemannian base. We also obtain sharp estimates for the horizontal radius and the total height,
and then we apply the filling theorem to horizontal symmetry and constant higher-order mean curvature. We present examples showing why strict positivity and spherical confinement matter.
\end{abstract}
\maketitle
\section{Introduction}

The problem~31 in Yau's list \cite[p.~677]{Yau} asks whether a closed, connected Euclidean hypersurface of constant scalar curvature must be a round sphere. Cheng and Yau \cite[Theorem~2]{CY} proved rigidity in the convex case, Ros \cite[Theorem~1]{Ros88} established rigidity for embedded hypersurfaces.
Yau, You, and Zhang \cite{YYZ} recently settled the immersed case.
A key step in their proof is a filling theorem: a closed, cooriented
hypersurface immersed in Euclidean space with nonnegative first
Newton transformation bounds a compact immersed domain. Combined
with the rigidity results of Ros and Pinkall, this yields the
Euclidean classification. We consider the corresponding rigidity problem in the products $\Q_c^n\times\R$, where $\Q_1^n=\Sp^n$ and $\Q_{-1}^n=\HH^n$. The Gauss equation gives
\begin{equation}\label{gauss}
\Scal=2\sigma_2+c(n-1)(n-2|T|^2),
\end{equation}
where $T$ is the tangential component of the vertical field and $\sigma_2$ is the $2$-symmetric function of the principal curvatures of the immersion. Thus, constant scalar curvature in these products gives a curvature equation that also involves the inclination of the hypersurface.

De Lima, Ramos, and dos Santos \cite[Theorem~7.2]{LRS} proved rotational rigidity for compact strictly convex elliptic Weingarten hypersurfaces in these products for $n\ge3$. Our first theorem obtains rigidity for the scalar curvature equation from the immersion alone in the hyperbolic product and under closed hemispherical confinement in the spherical product.

\begin{maintheorem}\label{A}
Let $n\ge2$ and let $f\colon\Sigma^n\to\Q^n_c\times\R$ be a closed connected immersed hypersurface with constant scalar curvature $\Scal=n(n-1)\kappa$. If $c=1$, assume that $f(\Sigma)\subset D\times\R$ for a closed hemisphere $D$ of $\Sp^n$. Then $\kappa>(c+1)/2$, the immersion $f$ is an embedding, and $f(\Sigma)$ is a rotational sphere whose induced metric has constant sectional curvature $\kappa$. It is unique up to isometries of $\Q^n_c\times\R$.
\end{maintheorem}

For $n\ge3$, we deduce both embeddedness and intrinsic constant sectional curvature from constant scalar curvature. We note that Manfio and Tojeiro \cite{MT} classified hypersurfaces in these products under the assumption of constant sectional curvature. In dimension two, the classification in the corresponding curvature ranges is due to Aledo, Espinar and G\'alvez \cite[Theorem~2]{AEG}. The assumption in Theorem~\ref{A} in the spherical case is sharp in the sense that dropping it permits closed embedded examples of topology $\Sp^1\times\Sp^2$ in $\Sp^3\times\R$, as shown in Section~\ref{sec:sharp}.

The proof uses Alexandrov reflection on an immersed filling. Gromov's construction by levels \cite{Gromov91,Gromov14}
provides a precedent for the filling argument and identifies
Riemannian cylinders as a natural setting for it.
The Euclidean filling theorem of Yau, You, and Zhang~\cite{YYZ}
motivates our next result. We prove the existence and uniqueness of
immersed fillings in generalized cylinders over an arbitrary
Riemannian base, under $P_1>0$, with the boundary parametrization
fixed.

\begin{maintheorem}\label{B}
Let $n\ge2$, let $(M^n,g_M)$ be a Riemannian manifold, let $J\subset\R$ be an open interval, and let $\lambda\colon M\times J\to(0,\infty)$ be smooth. Endow $X=M\times J$ with the metric
\[
\overline g=g_M+\lambda(x,t)^2dt^2.
\]
If $f\colon\Sigma^n\to X$ is a closed connected immersed hypersurface with a unit normal $N$ such that $P_1=nH\,\Id-A$ is positive definite, then there are a compact connected manifold $W^{n+1}$ with $\partial W=\Sigma$ and an immersion $F\colon W\to X$ such that $F|_{\Sigma}=f$ and $N$ points into $W$. Moreover, any two such fillings are related by a unique diffeomorphism preserving the given boundary parametrization and commuting with their maps to $X$.
\end{maintheorem}

Notice that the horizontal leaves are totally geodesic, and the positivity of $P_1$ controls both the mean curvature of regular horizontal sections and the Morse indices of the singular levels. These two facts govern the construction through regular and critical levels. The counterexample in Section~\ref{sec:sharp} shows that nonnegativity of $P_1$ alone is insufficient even for some complete simply connected bases.

\textbf{The paper is organized as follows.}
In Section~\ref{sec:prelim}, we fix our conventions and record the
formulas for horizontal sections. In Section~\ref{sec:filling}, we
prove Theorem~\ref{B}. In Section~\ref{sec:alex}, we develop the
reflection argument, prove Theorem~\ref{A}, and derive sharp estimates
for the horizontal radius and total height. In
Section~\ref{sec:applications}, we give applications of the filling
theorem. In Section~\ref{sec:sharp}, we construct counterexamples
showing the need for strict positivity in Theorem~\ref{B} and
hemispherical confinement in the spherical case of Theorem~\ref{A}.

\section{Preliminaries}\label{sec:prelim}

\subsection*{Conventions} On $\Sigma$ with unit normal $N$, we write $AX=-\bar\nabla_XN$, $\dt=T+\nu N$, and so $|T|^2+\nu^2=1$. Let $\sigma_r$ be the symmetric functions of the eigenvalues of $A$, $\sigma_1=nH$, and $\sigma_r=\binom nrH_r$. In a round sphere, we have $A>0$ for the inner normal. In an ordinary product ($\lambda\equiv1$), the height $t$ restricted to $\Sigma$ satisfies
\begin{equation}\label{hesst}
\nabla t=T,\qquad \Hess t=\nu A .
\end{equation}
Note that formula \eqref{gauss} follows from $K(e_i,e_j)=c(1-\ip{e_i}{T}^2-\ip{e_j}{T}^2)+A_{ii}A_{jj}-A_{ij}^2$ by summing over $i\ne j$. Moreover, if $\phi$ is a smooth function on the ambient space, then
\begin{equation}\label{touch}
\Hess(\phi|_\Sigma)=\overline{\Hess}\,\phi|_{T\Sigma}+\ip{\bar\nabla\phi}{N}A .
\end{equation}
Hence, at a maximum of $\phi|_\Sigma$ with $\bar\nabla\phi\neq0$ and $N=-\bar\nabla\phi/|\bar\nabla\phi|$, we have $A\ge1/|\bar\nabla\phi|\cdot\overline{\Hess}\,\phi|_{T\Sigma}$.

\subsection*{The G\aa rding cone} Let $\Gamma_r$ be the connected component of $\{\sigma_r>0\}$ containing $\Id$. This set is an open convex cone \cite[Theorem~2]{Garding}, $\Gamma_r\subset\Gamma_2=\{\sigma_1>0,\sigma_2>0\}$ for $r\ge2$, and $\partial\sigma_r/\partial A$ is positive definite on $\Gamma_r$, as follows from \cite[Lemma~1 and Theorem~2]{Garding}; see also \cite{CNS}. For $r=2$ this derivative is $P_1=\sigma_1\Id-A$. We also use that
\begin{equation}\label{mono}
A_0\in\Gamma_2,\ Q\ge0\ \, \text{implies}\, \ A_0+Q\in\Gamma_2,\, \text{and}\,\, \sigma_2(A_0+Q)\ge\sigma_2(A_0).
\end{equation}

The equality case in \eqref{mono} will also be useful. For $0\le s\le1$, set $A_s=A_0+sQ$. By \eqref{mono}, $A_s\in\Gamma_2$, and differentiating along this segment gives
\begin{equation}\label{newton-deficit}
\sigma_2(A_0+Q)-\sigma_2(A_0)
=\int_0^1\tr\big(P_1(A_s)Q\big)\,ds .
\end{equation}
Furthermore, in an orthonormal basis diagonalizing the positive semidefinite operator $Q$, with eigenvalues $q_i\ge0$, the integrand is
\[
\sum_{i=1}^n q_i\ip{P_1(A_s)e_i}{e_i}.
\]
Since $P_1(A_s)>0$, this expression is positive for every $s$ if $Q\ne0$ and vanishes identically if $Q=0$. In particular,
\begin{equation}\label{newton-equality}
\sigma_2(A_0+Q)=\sigma_2(A_0)\quad\text{iff}\quad Q=0
\, \text{for}\, A_0\in\Gamma_2,\ Q\ge0.
\end{equation}

\subsection*{Horizontal sections of generalized cylinders}
Let $(M,g_M)$ be a smooth Riemannian manifold without boundary,
and let $J\subset\mathbb R$ be an open interval. Consider the
generalized cylinder $X=M\times J$ with metric
$g_M+\lambda(x,t)^2dt^2$ as in Theorem~\ref{B}. Denote by
\[
E=\lambda^{-1}\dt,\qquad E=V+\nu N,\qquad |V|^2+\nu^2=1,
\]
the unit vertical field and its decomposition along an immersed hypersurface (so $V=T$ in the ordinary product). All horizontal leaves are isometric to $(M,g_M)$ and totally geodesic. Indeed, for horizontal vector fields $X_1,X_2$ independent of $t$, the Koszul formula gives
\[
2\ip{\bar\nabla_{X_1}X_2}{\dt}=-\dt\big(g_M(X_1,X_2)\big)=0.
\]
The result is tensorial in the second fundamental form of a leaf, so it holds for arbitrary tangent fields along that leaf. Moreover $\bar\nabla t=\lambda^{-1}E$ and hence $\nabla_\Sigma t=\lambda^{-1}V$. A point is critical for the height if and only if $V=0$. At such a point all tangent vectors are horizontal and $\overline{\Hess}\,t$ restricted to them vanishes, because the leaf is totally geodesic and $t$ is constant on it. By \eqref{touch},
\begin{equation}\label{hesst-general}
\Hess_\Sigma t(p)=\frac{\nu(p)}{\lambda(p)}A(p),
\qquad \nu(p)=\pm1.
\end{equation}

Assuming $P_1>0$, then the sum of any $n-1$ eigenvalues of $A$ is positive. Thus,
\begin{equation}\label{index}
A\text{ has at most }n-2\text{ nonpositive eigenvalues}.
\end{equation}
Moreover, $H>0$. Let $\tau$ be a regular value of $t|_\Sigma$. Then $\Sigma^\tau=\Sigma\cap t^{-1}(\tau)$, viewed in the horizontal leaf $M$, has normal
\(
\eta=\frac{N-\nu E}{|V|}.
\)
For a vector $X_1$ tangent to $\Sigma^\tau$, using the fact that the leaf is totally geodesic, we obtain $\ip{\bar\nabla_{X_1}X_1}{E}=0$, and its second fundamental form in the section with normal $\eta$ is $1/|V|\cdot\ip{AX_1}{X_1}$. With $e=V/|V|$, taking the trace over the orthogonal complement of $e$ in $T\Sigma$ yields
\begin{equation}\label{section}
h_\tau=\frac{\tr A-\ip{Ae}{e}}{|V|}
=\frac{\ip{P_1e}{e}}{|V|}>0.
\end{equation}
These are the only curvature identities for the height and its sections needed in the sweep. In the critical-point formula, the positive factor $1/\lambda$ preserves all inertia indices, and the mean curvature formula for the horizontal sections uses the same metric $g_M$ at every height. No derivative of both horizontal and vertical components of $\lambda$ has to vanish.

\section{The filling theorem}\label{sec:filling}

An \emph{immersed domain} in a Riemannian manifold $X$ is a compact manifold $\Omega$ with boundary, of the dimension of $X$, with an immersion $F\colon\Omega\to X$. All manifolds and immersions are smooth unless otherwise specified. An immersion of equal dimensions is locally a diffeomorphism onto its image in a boundary chart, not necessarily a covering or globally injective. We always distinguish points in the filling from their images, and use $F$ to identify tangent spaces. We give $\Omega$ the induced metric and denote by $\eta$ the inner unit normal of $\partial\Omega$. The second fundamental form of $\partial\Omega$ is taken with respect to $\eta$, and $h$ denotes its trace.

\begin{lemma}\label{collar}
Let $K\subset X$ be compact and let $\Lambda,h_0>0$. There is $w_0=w_0(X,K,\Lambda,h_0)>0$ such that, for every immersed domain $F\colon\Omega\to X$ with $F(\partial\Omega)\subset K$, second fundamental form of norm at most $\Lambda$ and $h\ge h_0$ on $\partial\Omega$, the map $(x,\rho)\mapsto\exp_x(\rho\eta(x))$ is defined on $\partial\Omega\times[0,w_0]$ and embeds it in $\Omega$.
\end{lemma}
\begin{proof}
Choose $w_1>0$ so the closed $w_1$-neighborhood $K_1$ of $K$ is compact. By decreasing $w_1$, the inward normal exponential map has nonsingular differential up to distance $w_1$ wherever it is defined. Indeed, the tangential differential is a Jacobi matrix with initial data $B(0)=I$, $B'(0)=-A_{\partial\Omega}$ in parallel frames (see \cite[\S\,3.1.2(i)]{HK78}). The integral equation
\[
 B(r)=I-rA_{\partial\Omega}-\int_0^r(r-u)\mathcal R(u)B(u)\,du
\]
and bounds on $A_{\partial\Omega}$ and the curvature operator $\mathcal R$ along the normal geodesic give \linebreak $\|B(r)-I\|<1/2$ for $0\le r\le w_1$, uniformly. This argument needs only the ambient compact neighborhood, and the geodesic is considered in the filling as long as it has not met its boundary.

For each fixed filling $\Omega$, applying the tubular neighborhood
theorem to $\partial\Omega$ \linebreak (see \cite[Theorem~5.25 and Example~6.44]{Lee2018}) gives an
embedded inward normal collar of positive width.
Let $w$ be the supremum of all such widths for $\Omega$. Suppose $w<w_1$. The compactness of the filling gives limiting endpoints of normal segments of length $w$. A first such segment cannot return to $\partial\Omega$. Indeed, near its endpoint, the segment would meet the local inward
normal collar at a point whose normal parameters in both branches
are strictly less than $w$. More explicitly, near the terminal boundary point, the collar covers a relatively open neighborhood in $\Omega$, and its inverse has a normal parameter tending to zero. Nor can a branch at distance $w$ meet a branch at a distance strictly between $0$ and $w$, since the latter is in the open collar, and then the branch approaching distance $w$ already intersects it. If the map remained injective at width $w$, local invertibility and compactness would extend its injectivity and definition slightly beyond $w$. Hence, there are distinct $x,x'\in\partial\Omega$ whose inward normal geodesics meet at distance $w$ in $\inter\Omega$.

At the intersection point $z$, the two normal coordinate charts are nonsingular. The two open half-neighborhoods swept out by parameters less than $w$ are disjoint. Their tangent half-spaces must therefore be opposite, so the velocity vectors at $z$ are opposite. Concatenating the two segments and reversing the second gives a smooth geodesic $\gamma$ of length $2w$, perpendicular to the boundary at both ends.

We claim that $\gamma$ is a local minimizer among all curves with endpoints on the boundary. In fact, each of its half-segments has a neighborhood carrying a smooth branch of the normal parameter (also near $z$, by local nonsingularity). Moreover, along these branches $|\nabla\rho|=|\nabla\rho'|=1$ by the Gauss lemma. For a curve sufficiently close to $\gamma$ in $C^1$, each half
of the curve lies in the corresponding normal coordinate
neighborhood, and its arclength midpoint $q$ lies in both.
Using the fact that each normal parameter vanishes at the corresponding
boundary endpoint and both have unit gradients, we have $\rho(q),\rho'(q)\le L/2$, where $L$ is
the total length of the curve. If $L<2w$, both parameters are strictly less than $w$ and positive, contradicting the injectivity of the collar on $[0,w)$. Smooth variations with endpoints on the boundary and close to $\gamma$ stay in the filling; the geodesic meets the boundary transversely at both ends and is otherwise interior.

Set $m=\dim X$ and $C_K=\max_{K_1}|\Ric|$. Taking a parallel transport of an orthonormal basis of the perpendicular space of $\gamma'$ along $\gamma$, these $m-1$ fields are tangent to the boundary at both endpoints and may be realized by such variations. So, the index form, with the convention that $h$ is the trace for the inward normal, gives, after summation
\[
 0\le -\int_\gamma\Ric(\gamma',\gamma')\,d\ell-h(x)-h(x')
 \le 2wC_K-2h_0.
\]
Thus, a first collision before $w_1$ requires $w\ge h_0/C_K$ if $C_K>0$, and cannot occur if $C_K=0$. It suffices to take
\[
 w_0=\tfrac12\min\{w_1,h_0/C_K\},
\]
interpreting $h_0/0=+\infty$. This choice is independent of the filling.
\end{proof}

\begin{lemma}\label{induced}
Let $\Omega$ be a compact manifold with boundary, $I=[a,b]$, and let $F_s\colon\Omega\to M$, $s\in I$, be immersions such that $(x,s)\mapsto F_s(x)$ and its first $x$-derivatives are continuous in $(x,s)$. Assume that $\partial\Omega$ has a collar $c\colon\partial\Omega\times[0,w]\to\Omega$ such that $F_s\circ c(y,\rho)=E_s(y,\rho)$ for all $s\in I$, where $E_s$ is defined and smooth in $(y,\rho,s)$ also for $\rho\in(-w,0]$. Then
\[
G\colon\Omega\times I\to M\times\R,\qquad G(x,s)=(F_s(x),s),
\]
is a local homeomorphism (of manifolds with corners onto relatively open subsets of the corresponding corner models). Therefore, $\Omega\times I$ carries a unique smooth structure for which $G$ is a local diffeomorphism, and no regularity of $F_s$ in $s$ beyond continuity is needed.
\end{lemma}
\begin{proof}
First, at an interior points we use the inverse function theorem with a parameter. If $F_{s_0}$ maps a neighborhood $U$ of $x_0$ diffeomorphically onto $V$, then, by $C^1$-continuity in $s$, there are $\delta>0$ and a ball $B\subset V$ such that for $|s-s_0|<\delta$ the map $F_s|_U$ is injective, $F_s(U)\supset B$, and its inverse is continuous in $(y,s)$. Hence, $G$ is injective and open near $(x_0,s_0)$. Near $\partial\Omega$ we extend $F_s$ by $E_s\circ c^{-1}$ to $\rho\le0$ and argue in the resulting manifold without boundary. So, the image of $\partial\Omega\times I$ is the smooth hypersurface $(y,s)\mapsto(f_s(y),s)$. Finally, at the corners $\partial\Omega\times\{a,b\}$, we use the same argument as in a corner model. A local homeomorphism onto a smooth manifold induces a unique smooth structure making it a local diffeomorphism.
\end{proof}

\begin{lemma}\label{isotopy}
Let $f_s\colon S\to X$, $s\in[a,b]$, be a smooth family of immersions of a closed manifold $S$ with unit normals $\eta_s$ such that $h_s>0$. If $f_a$ bounds an immersed domain with inner normal $\eta_a$, then there are a compact manifold $\Omega$ with $\partial\Omega=S$ and immersions $F_s\colon\Omega\to X$, continuous in $s$, with first $x$-derivatives continuous in $(x,s)$, with $F_s|_S=f_s$ and inner normal $\eta_s$. Moreover, there are $\rho_1>0$ and a collar $c\colon S\times[0,\rho_1]\to\Omega$, independent of $s$, such that $F_s\circ c(y,\rho)=\exp_{f_s(y)}(\rho\,\eta_s(y))$ for all $s\in[a,b]$.
\end{lemma}
\begin{proof}
By compactness, Lemma \ref{collar} gives the same width $w_0$ for every immersed domain bounded by some $f_s$. Given such a domain $(\Omega,F_s)$, let $\chi\colon[0,w_0]\to[0,1]$ be smooth, equal to $1$ on $[0,w_0/4]$ and to $0$ on $[w_0/2,w_0]$. For $s'\ge s$ define $F_{s'}$ as $F_s$ outside the collar, and on it by
\[
F_{s'}(x,\rho)=\exp_{f_{\bar s}(x)}\left(\rho\,\eta_{\bar s}(x)\right),\qquad \bar s=s+(s'-s)\chi(\rho).
\]
For clarity, write $E_s(x,\rho)=\exp_{f_s(x)}(\rho\eta_s(x))$. With any fixed metric on $S$, the least singular value of $dE_s$ on the compact parameter space $S\times[0,w_0]\times[a,b]$ is bounded below by some $\lambda_0>0$, by the Jacobi bound above. In a finite family of ambient charts, the chain rule gives a uniform estimate
\[
 \|d(E_{\bar s})-dE_s\|\le C|s'-s|,
\]
where the notation on the left includes the derivatives of $\bar s$ in the normal parameter. The estimate follows from smooth dependence on $(s,x,\rho)$ and $|\partial_\rho\bar s|\le |s'-s|\|\chi'\|_\infty$. Taking a uniform step sufficiently small (in particular $C|s'-s|<\lambda_0/2$ in the chosen charts) preserves full rank. The map agrees with $F_s$ on a neighborhood of the outer collar edge, and its inward normal at $\rho=0$ is $\eta_{s'}$. Finitely many steps cover $[a,b]$. In the step $s_i\to s_{i+1}$ let $c_i\colon S\times[0,w_0]\to\Omega$ be the collar defined by the metric induced by $F_{s_i}$, so that $F_{s_i}\circ c_i=E_{s_i}$. Then $F_s=E_{\bar s}\circ c_i^{-1}$ on $c_i(S\times[0,w_0])$ and $F_s=F_{s_i}$ outside it, for $s\in[s_i,s_{i+1}]$, with $\bar s=s_i+(s-s_i)\chi(\rho)$. The collars $c_i$ may a priori change from one step to the next, and then $F_s$ is smooth in $s$ on each subinterval but in general only continuous (with $x$-derivatives continuous) at the points $s_i$. We now show that a common collar exists near $\partial\Omega$.

\smallskip
\emph{Compatibility of collars.} Put $\rho_1=w_0/4$. We claim that $c_{i+1}=c_i$ on $S\times[0,\rho_1]$ for every $i$. Since $\chi=1$ on $[0,\rho_1]$,
\[
F_{s_{i+1}}\circ c_i(y,\rho)=E_{s_{i+1}}(y,\rho)=\exp_{f_{s_{i+1}}(y)}\big(\rho\,\eta_{s_{i+1}}(y)\big),\qquad 0\le\rho\le\rho_1 .
\]
Give $\Omega$ endowed with the metric induced by $F_{s_{i+1}}$, for which $F_{s_{i+1}}$ is a local isometry. The curve $\rho\mapsto c_i(y,\rho)$ has as image under $F_{s_{i+1}}$ a geodesic of $X$, hence it is a geodesic of $\Omega$, and its initial velocity is the inner unit normal of $\partial\Omega$, because $dF_{s_{i+1}}$ maps it to $\eta_{s_{i+1}}(y)$. By the definition of $c_{i+1}$ and uniqueness of geodesics, $c_i(y,\rho)=c_{i+1}(y,\rho)$ for $0\le\rho\le\rho_1$. Furthermore, by induction, all the collars agree on $S\times[0,\rho_1]$ with $c:=c_0|_{S\times[0,\rho_1]}$. For $s\in[s_i,s_{i+1}]$ we then have $F_s\circ c=E_{\bar s}=E_s$ on $S\times[0,\rho_1]$, again because $\chi=1$ there. The map $E_s(y,\rho)=\exp_{f_s(y)}(\rho\,\eta_s(y))$ is smooth in $(y,\rho,s)$, also for $\rho\in(-\rho_1,0]$ after shrinking $\rho_1$, since $(f_s,\eta_s)$ is a smooth family. This proves the last assertion of the lemma, and shows that the hypotheses of Lemma~\ref{induced} hold with the single collar $c$ and the maps $E_s$, although $F_s$ itself is only continuous in $s$, with continuous $x$-derivatives, at the points $s_i$.
\end{proof}

Write $f=(\pi,t)$ with $\pi\colon\Sigma\to M$, in the generalized cylinder $X$ of Theorem~\ref{B}. Fix a closed interval $[a,b]\subset J$ whose interior contains the range of $t$; all height perturbations, critical-level neighborhoods and initial and final regular slices can be taken inside this interval. The unit vertical field and $\nu$ now have the meanings above. We give the proof for the full generalized metric, including the critical-level continuation.

\smallskip
\begin{lemma}\label{morse-red}
If the existence statement of Theorem~\ref{B} holds for immersions whose height is a Morse function with distinct critical values, then it holds for every immersion in Theorem~\ref{B}.
\end{lemma}
\begin{proof}
Let $t_j\to t|_\Sigma$ in $C^\infty$ be the Morse functions with distinct critical values, and put $f_j=(\pi,t_j)$. For large $j$, $f_j$ is an immersion with $P_1>0$, and its second fundamental form and mean curvature satisfy the bounds $|A|\le\Lambda$ and $nH\ge h_0>0$ independent of $j$. If $f_j$ has a filling $W_j$, applying Lemma \ref{collar} in the generalized ambient metric on $X$ gives $W_j$ a collar of width independent of $j$. The straight interpolation of the two height functions, $(1-s)t_j+st$, converges to $t$ uniformly in $s$ in every $C^k$ norm. Thus, its immersions and coorientations have uniform bounds, and their collar parametrizations converge in $C^1$. Moreover, the cutoff estimate in Lemma~\ref{isotopy} applies directly with the difference tending to zero, with the same positive lower bound for the collar differentials. Finally, for large $j$ we can change the immersion of $W_j$ in this collar so that its boundary values become $f$.
\end{proof}

\smallskip
For a regular value $\tau$, a \emph{filling up to $\tau$} is a compact manifold $W^\tau$ with corners, with an immersion $F$ into $M\times(J\cap(-\infty,\tau])$, whose boundary consists of $\Sigma\cap\{t\le\tau\}$, where $F=f$ and $N$ points inward, and of the slice $\Omega^\tau=(t\circ F)^{-1}(\tau)$. The slice is an immersed domain in $M$ bounded by $\Sigma^\tau$ with inner normal $\eta$. We also require that
\begin{equation}\label{noclosed}
\text{every component of }\Omega^\tau\text{ has nonempty boundary.}
\end{equation}
For $a\le\tau<\min t$ we take $W^\tau=\emptyset$.

\begin{lemma}\label{regular-step}
Let $\tau<\tau'$ be regular values of $t|_\Sigma$ with no critical values in $[\tau,\tau']$. Every filling up to $\tau$ extends to a filling up to $\tau'$.
\end{lemma}
\begin{proof}
First, the horizontal sectionsare parametrized by the flow of $\nabla t/|\nabla t|^2$ as a family of immersions with $h>0$ given in \eqref{section}. From Lemma \ref{isotopy}, $F_s\colon\Omega^\tau\to M$, and we attach $\Omega^\tau\times[\tau,\tau']$ with the map $(x,s)\mapsto(F_s(x),s)$. The identification is along the top slice. In interior points of the seam the two image charts cover opposite sides of $t=\tau$, and at a point of its boundary, regularity of the height on the lateral hypersurface makes the local image a wedge bounded by the lateral graph and the top slice. In the union the former seam disappears, and by Lemma~\ref{induced}, applied with the common collar $c$ and the maps $E_s$ given by Lemma~\ref{isotopy}, the map $G(x,s)=(F_s(x),s)$ on $\Omega^\tau\times[\tau,\tau']$ is a local homeomorphism. We give $\Omega^\tau\times[\tau,\tau']$ the smooth structure for which $G$ is a local diffeomorphism. Near the seam $\Omega^\tau\times\{\tau\}$ the structure of $W^\tau$ is also induced by $F$ (a local diffeomorphism onto open subsets of $X$ determines the smooth structure uniquely), so the two structures agree. Thus, $W^\tau\cup\Omega^\tau\times[\tau,\tau']$ is a manifold with corners, and $F$ is an immersion on it. At the lateral boundary, $G$ restricts to the smooth immersion $(y,s)\mapsto(f_s(y),s)$ of the sections of $\Sigma$, and so the boundary parametrization by $f$ stays smooth. Property \eqref{noclosed} is preserved.
\end{proof}

\smallskip
\subsubsection*{Passage through a critical level.}\emph{Step 3: notation at a critical value.} Let $t_*$ be a critical value, attained at the critical point $p$, let $x_0=\pi(p)$, and let $r_0>0$ be such that $[t_*-r_0,t_*+r_0]\subset(a,b)$ and $t_*$ is its only critical value. Near $p$, $\Sigma$ is the graph $t=t_*+u(x)$, where $u(x_0)=0$ and $du(x_0)=0$. At this point the projection identifies $T_p\Sigma$ isometrically with $T_{x_0}M$. By \eqref{hesst-general},
\[
\Hess_M u(x_0)=\frac{\nu(p)}{\lambda(x_0,t_*)}A(p),\qquad\nu(p)=\pm1,
\]
is nondegenerate. Thus upward and downward critical points have the same Morse-index restrictions as in the ordinary product. Let $\chi\ge0$ be a bump function with $\chi=1$ near $x_0$, supported in the interior of a closed coordinate ball $\mathcal B$ compactly contained in the graph chart, on which $|u|<r_0/4$. Choose the ball so that $x_0$ is its only critical point of $u$. For small $\varepsilon>0$ put
\[
v_s=u+2(1-s)\varepsilon\chi,\qquad 0\le s\le1 .
\]
So, $v_1=u$, and let $\Sigma'$ be the hypersurface obtained from $\Sigma$ by replacing the graph of $t_*+u$ by the graph of $t_*+v_0$. For $\varepsilon$ small and all $s$, from the openness in the $C^2$ topology, the graph of $t_*+v_s$ has $P_1>0$. Since $\chi=1$ near $x_0$, the differential is unchanged there, and on the compact complement $|du|$ has a positive lower bound. So, no new critical point occurs for small $\varepsilon$. The Hessian of the height graph function $v_s$ at $x_0$ equals that of $u$ (though its shape operator may be rescaled because $\lambda$ is evaluated at the shifted height). Hence the Morse index is unchanged. For any graph $t=w(x)$ its upward and downward unit normals are
\[
N_{\pm}=\pm\frac{E-\lambda\nabla^M w}
{\sqrt{1+\lambda^2|\nabla^M w|^2}},
\]
with $\lambda$ evaluated along the graph. This formula verifies the horizontal normal signs used below. In particular, the corresponding critical value of $\Sigma'$ is $t_*+2\varepsilon$. Moreover, $\Sigma'=\Sigma$ at levels below $t_*-r_0/2$. By Lemma~\ref{regular-step} applied to $\Sigma'$, a filling of $\Sigma$ up to $t_*-r_0$ extends to a filling $W'$ of $\Sigma'$ up to $t_*+\varepsilon$. We construct from $W'$ a filling of $\Sigma$ up to $t_*+\varepsilon$. Define
\[
G=\{(x,t):x\in\mathcal B,\ v_1(x)\le t-t_*\le v_0(x),\ t\le t_*+\varepsilon\}.
\]

\smallskip
\begin{figure}[htbp]
\centering
\begin{tikzpicture}[scale=.82,>=Stealth]
\begin{scope}
\fill[orange!27] (-1.45,.8) parabola bend (0,-.35) (1.45,.8)--cycle;
\draw[teal!75!black,thick,dashed] (-2,2.15) parabola bend (0,1.15) (2,2.15);
\draw[orange!80!black,thick] (-2,1.84) parabola bend (0,-.35) (2,1.84);
\draw[densely dashed] (-2.25,.8)--(2.25,.8) node[right] {$t_*+\varepsilon$};
\draw[->,thick] (0,-.32)--(0,.43) node[right]{$N$};
\node[above] at (0,2.48) {Addition ($\nu=1$)};
\node at (-.75,.36) {$G$};
\node[below] at (0,-.35) {$u$};
\node[above] at (0,1.15) {$v_0$};
\end{scope}
\begin{scope}[xshift=6.3cm]
\fill[teal!14] (-2,-1.5)--(2,-1.5)--(2,-.9) parabola bend (0,2.3) (-2,-.9)--cycle;
\fill[orange!27] (-2,-.9) parabola bend (0,2.3) (2,-.9) -- (2,-.9) parabola bend (0,.7) (-2,-.9)--cycle;
\fill[white] (-2.2,1.8) rectangle (2.2,2.65);
\begin{scope}
\clip (-2.3,-1.5) rectangle (2.3,1.8);
\draw[teal!75!black,thick] (-2,-.9) parabola bend (0,2.3) (2,-.9);
\end{scope}
\begin{scope}
\clip (-2.3,1.8) rectangle (2.3,2.4);
\draw[teal!75!black,thick,dashed] (-2,-.9) parabola bend (0,2.3) (2,-.9);
\end{scope}
\draw[orange!80!black,thick] (-2,-.9) parabola bend (0,.7) (2,-.9);
\draw[densely dashed] (-2.25,1.8)--(2.25,1.8);
\draw[->,thick] (0,.65)--(0,-.08) node[right]{$N$};
\node at (0,2.5) {Removal ($\nu=-1$)};
\node at (0,1.33) {$G$};
\node at (-1.08,-.98) {$W'$};
\node at (1.8,.45) {$v_0$};
\end{scope}
\end{tikzpicture}
\caption{Local schematic profiles (extrema shown). The orange region is inserted or removed below the dashed top level. The removal is valid only after constructing its lift into the chosen abstract sheet.}
\label{fig:sweep}
\end{figure}
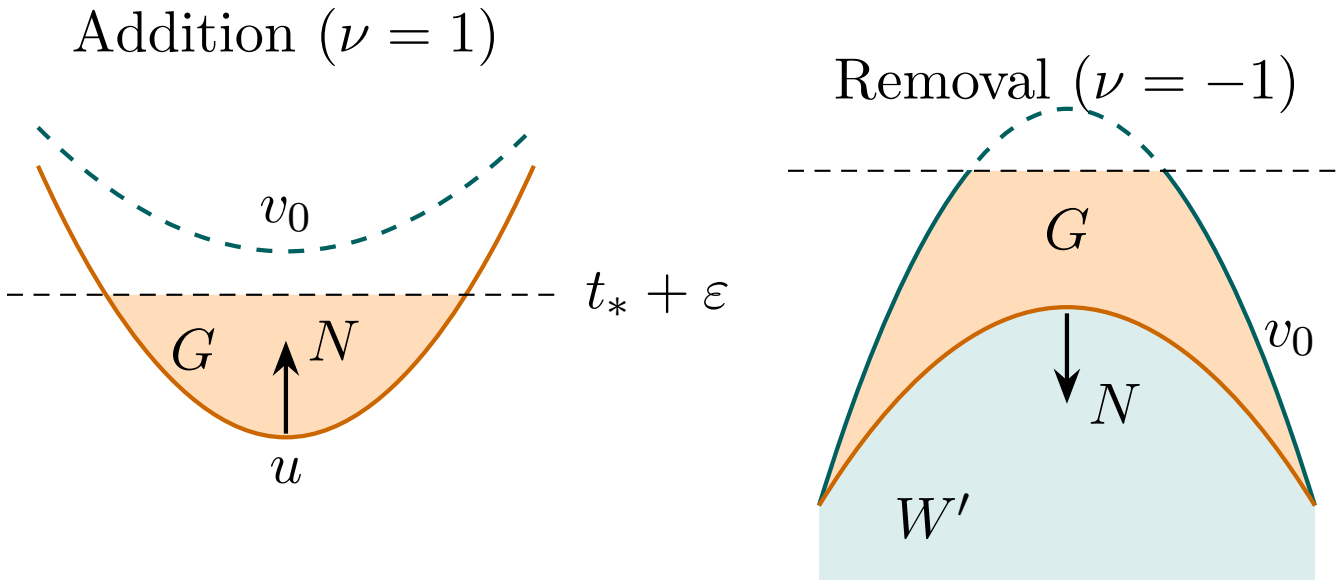

\begin{lemma}\label{crit-add}
In the setup above, if $\nu(p)=1$, gluing $G$ to $W'$ gives a filling of $\Sigma$ up to $t_*+\varepsilon$.
\end{lemma}
\begin{proof}
Here $N$ is the normal pointing upward, and so $W'$ lies above the graph of $t_*+v_0$. We glue $G$ to $W'$ along $\{t=t_*+v_0(x)\le t_*+\varepsilon\}$. The gluing is along the specified parametrized sheet, not along all its ambient preimages. At points where the thickness vanishes, i.e., $\chi=0$, the local union is simply the original graph chart with its lower boundary replaced by $u$. At positive thickness, the two relative half-charts join to the local region $t-t_*\ge u$ which are truncated at the top level. Thus, the quotient is compact and Hausdorff (closed gluing along an embedded sheet); these image charts give it the required smooth corner structure. The result is a filling of $\Sigma$ up to $t_*+\varepsilon$ (see Figure~\ref{fig:sweep}; if $p$ is a local minimum of $t|_\Sigma$, $G$ is a new component near $x_0$, for $\varepsilon$ small.) By \eqref{index} the index of $x_0$ as a critical point of $u$ is at most $n-2$. So $x_0$ is not a local maximum of $u$. Then every component $K$ of the added part $\{u\le\varepsilon\le v_0\}$ of the slice meets the new boundary $\{u=\varepsilon\}$. Otherwise $u<\varepsilon\le v_0$ on $K$, and so $\chi>0$ on $K$. Moreover, the added part coincides with $\{v_0\ge\varepsilon\}$ near $K$, and $v_0$ has a local maximum on $K$. A nonzero differential at a maximizing point would give an increasing curve in the same superlevel component. Also, at the only critical point $x_0$, a positive Hessian direction would do the same. This would force $x_0$ to be a local maximum of $u$,
contrary to the Morse index bound. Hence every component
of the added part meets the new boundary, and any component
of the resulting slice, that contains an added piece of
positive thickness, therefore meets the new boundary.
The remaining components retain their old boundary,
including at points where the thickness is zero.
This proves \eqref{noclosed}.
\end{proof}

\smallskip
\begin{lemma}\label{crit-remove}
In the setup above, if $\nu(p)=-1$, the region $G$ lifts to $W'$, and removing the portion of the lift above the original graph gives a filling of $\Sigma$ up to $t_*+\varepsilon$.
\end{lemma}
\begin{proof}
Now, $W'$ lies below the graph of $t_*+v_0$, and we have to remove $G$ from $W'$. This requires showing that $G$ is contained in $W'$, that is, that there is a lift
\[
J\colon G\to W',\qquad F\circ J=\text{inclusion},
\]
which maps $\{t=t_*+v_0\}$ to the corresponding sheet of $\Sigma'$ and sends the points of $\{t=t_*+v_1(x)\}$ with $\chi(x)>0$ into the complement of $\Sigma'$.

Let $G_s=\{(x,t):x\in\mathcal B,\ v_s(x)\le t-t_*\le v_0(x),\ t\le t_*+\varepsilon\}$ and let $\Phi_s=\{(x,t)\in G_s:t-t_*=v_s(x)\}$ be its front. These sets are compact, $G_s$ increases with $s$, and $G_0=\Phi_0$. All lateral boundary points that can be encountered by the moving region have height in $(t_*-r_0,t_*+\varepsilon]$, and so all their height sections on $\Sigma'$ are regular. We call a lift admissible if it agrees with the prescribed graph parametrization on $\Phi_0$ and every point of $G_s\setminus\Phi_0$ is disjoint from the lateral boundary of $W'$ (points on the top slice are allowed). Requiring this for the whole region instead of only its front makes continuation explicit. All levels $t\le t_*+\varepsilon$ are regular for $\Sigma'$ near $p$, since its critical value there is $t_*+2\varepsilon$, so the slices of $W'$ near the points considered below have smooth boundary.

The construction of $J$ is organized in six claims. Claim~1 shows that admissible lifts are unique, and so that lifts for different values of $s$ agree. Claim~2 gives the lift for small $s$ and a continuous lift on $\mathcal U=\bigcup_{s<s^*}G_s$, where $s^*$ is the supremum of the admissible parameters. Claim~3 extends $J$ continuously to $G_{s^*}$. Claim~4 shows that the extended lift does not meet $\Sigma'$ on the new front, at the critical point (a) and elsewhere (b). Claim~5 shows that $s^*=1$, and Claim~6 removes $J(G\setminus\Phi_1)$ and checks that what remains is a filling. Let $k$ be the index of $\Hess u(x_0)$, that is, the number of positive eigenvalues of $A(p)$; by \eqref{index} $k\ge2$, and this is used in Claims~1 and 3. When $k=n$, in particular when $n=2$, there are no $y$-variables in the Morse coordinates below: the set $\{|y|\le|\xi|\}$ is a full neighborhood of $x_0$, and $\{|y|<|\xi|\}$ is a punctured ball, which is connected because $n\ge2$. All the arguments hold verbatim with $y$ omitted.

\emph{Claim 1: uniqueness of lifts.} We claim that every component $K$ of a slice
$\{v_s\le t-t_*\le v_0\}$ of $G_s$ meets $\Phi_0$.
Otherwise, $v_s\le t-t_*<v_0$ on $K$. It follows that
$\chi>0$ on $K$ and that the slice coincides with
$\{v_s\le t-t_*\}$ near $K$. Let $v_s$ attain its minimum
on $K$ at a point $x$. If the differential were nonzero
at $x$, there would be a curve in the same component
along which $v_s$ decreases from its minimum. At the only
possible critical point $x_0$, a negative Hessian direction
would likewise give a decreasing curve in the sublevel set
that stays in $K$. Thus $x_0$ would have to be a local
minimum of $u$. However, by \eqref{index}, $A$ has at least
two positive eigenvalues at $p$. Consequently,
$\Hess u(x_0)=-A/\lambda(x_0,t_*)$ has index $k\ge2$,
which gives a contradiction.

For two lifts, the set where they agree in each connected
slice component $K$ is closed by continuity and relatively
open by local injectivity of $F$. This set is nonempty
because $K$ meets $\Phi_0$, where both lifts agree with the
prescribed graph parametrization. Thus the lifts coincide
on every slice and hence on $G_s$. In particular, the lifts
for different values of $s$ are compatible.

\emph{Claim 2: local lifting and continuation of $J$.}
We use the following elementary chart observation. If $K$ is a compact
subset of a compact manifold with corners and a full-rank map $F$ is
injective on $K$, then $F$ is injective on a relative neighborhood of
$K$. Indeed, otherwise there would be pairs of distinct points with
the same image and with both points approaching $K$. By compactness,
a subsequence of these pairs converges to two points of $K$. They
coincide by injectivity on $K$, contradicting local injectivity at
their common limit. At a regular lateral-top corner, the image of a
small chart is the intersection of the two indicated sides of the
lateral graph and the top slice. The corresponding descriptions at
a single face and at an interior point follow from the same local
inverse theorem.

The parametrized graph $\Phi_0$ defines a compact embedded
subset of $W'$ on which $F$ is injective. By the chart
observation, $F$ remains injective on a relative neighborhood
of this subset. The image of that neighborhood contains a
relative neighborhood $O_0$ of $\Phi_0$ in
\[
L=\{(x,t):x\in\mathcal B,\ t-t_*\le v_0(x),\ t\le t_*+\varepsilon\}.
\]
This follows from the downward coorientation of the graph
and the regularity of its intersection with the top slice.
Let $J_0$ be the inverse of $F$ on $O_0$ given by this choice
of neighborhood. The same local chart description and the
compactness of $\Phi_0$ allow us to shrink $O_0$ so that
$J_0$ maps $O_0\setminus\Phi_0$ away from the lateral boundary.

Since $0\le v_0-v_s\le 2s\varepsilon\chi$, any limit of points
in $G_s$ as $s\downarrow0$ lies in $\Phi_0$. Thus
$G_s\subset O_0$ for all sufficiently small $s$, and $J_0|_{G_s}$
is an admissible lift.

We next show that $J_0$ agrees with every admissible lift at points
of $G_s$ where $\chi$ is sufficiently small, uniformly in
$s\in[0,1]$. On $\Phi_0$ this is part of the definition. Let
$P=(x,t)\in G_s\setminus\Phi_0$, put $a=t-t_*$, and suppose that
$\chi(x)$ is sufficiently small. In a neighborhood of
$\{\chi=0\}\cap\mathcal B$ consider the horizontal vector field
\[
 X=-\frac{\nabla^M v_0}{|\nabla^M v_0|^2}.
\]
It is well defined there since the only critical point of $v_0$
is $x_0$, where $\chi=1$. Since $d\chi=0$ on $\{\chi=0\}$, the
neighborhood can be chosen so that, uniformly in $s\in[0,1]$,
\[
 dv_0(X)=-1,\qquad
 dv_s(X)=dv_0(X)-2s\varepsilon\,d\chi(X)\le-\tfrac12.
\]
Follow the flow of $X$ from $x$ at fixed height $t$ until $v_0=a$.
The required time is
\[
 v_0(x)-a\le v_0(x)-v_s(x)\le 2\varepsilon\chi(x).
\]
For $\chi(x)$ sufficiently small, the starting point is uniformly
close to the zero set and the flow remains in the chosen
neighborhood for this time. Along the path we have
$v_s\le a\le v_0$. The path cannot reach $\partial\mathcal B$
before its endpoint, since $\chi=0$ on $\partial\mathcal B$ and
there $v_s=v_0$, whereas $v_0>a$ before the endpoint. Thus the
path stays in $G_s$ and ends in $\Phi_0$.

The speed of the flow is bounded near the zero set, so the path
has length at most a fixed constant times $\chi(x)$. By compactness
of $\Phi_0$, the whole path lies in $O_0$ when $\chi(x)$ is
sufficiently small. Along this path, $J_0$ and any admissible lift
agree at the endpoint in $\Phi_0$. Their agreement set is both
open, by local injectivity of $F$, and closed, by continuity.
They therefore agree at $P$.

Let $s^*$ be the supremum of the parameters admitting an admissible
lift. Existence is downward closed by restriction, and $s^*>0$.
Put $\mathcal U=\bigcup_{s<s^*}G_s$. By Claim~1 the lifts agree on
overlaps. At a point of $\mathcal U$ with $\chi>0$ we have
$v_{s^*}(x)<t-t_*$. Hence some $G_s$ with $s<s^*$ contains a
relative neighborhood of that point in $\mathcal U$. Near
$\{\chi=0\}$ the lifts agree with $J_0$, as shown above.
Together these facts give a continuous lift $J$ on $\mathcal U$.

\emph{Claim 3: extension of $J$ to the front.}
Near points of $\Phi_{s^*}$ with $\chi=0$, the lift extends by
$J_0$. Let $P=(x_P,t_P)\in\Phi_{s^*}$ with $\chi(x_P)>0$.
We show that $P$ has arbitrarily small neighborhoods $V$ such
that $V\cap\mathcal U$ is connected. Since
$v_0(x_P)>v_{s^*}(x_P)$, the inequality involving $v_0$ is
inactive near $P$. There $\mathcal U$ is given by
$v_{s^*}(x)<t-t_*$ and $t\le t_*+\varepsilon$. If $x_P\ne x_0$,
then $dv_{s^*}(x_P)\ne0$. Use
$v_{s^*}(x)-v_{s^*}(x_P)$ as a horizontal coordinate. The two
inequalities are linear in this coordinate and the relative
height, so their intersection with a small coordinate box is
convex and connected.

If $x_P=x_0$, use Morse coordinates
$(\xi,y)\in\mathbb R^k\times\mathbb R^{n-k}$ and put
$w=t-t_*-v_{s^*}(x_0)$. Near $P$, the strict inequality defining
$\mathcal U$ is
\[
 -|\xi|^2+|y|^2<w,\qquad k\ge2.
\]
At the top level there is also the constraint $w\le0$. In this
case, the vertical segment from any point of $V\cap\mathcal U$
to $w=0$ stays in $\mathcal U$. In a small horizontal ball the
set $\{|y|<|\xi|\}$ is path connected: contract $y$ to zero and
join the nonzero $\xi$ coordinates inside the punctured
$k$-ball. If $P$ is below the top level, use
\[
 V=\{|(\xi,y)|<\delta,\ |w|<2\delta^2\}
\]
with $\delta$ small enough. Every point of $V\cap\mathcal U$
can be joined vertically to the level $w=\delta^2$, and the
whole section of $V$ at that level lies in $\mathcal U$.
Thus $V\cap\mathcal U$ is connected in both cases. These
neighborhoods can be chosen nested. The same local descriptions
show that $\mathcal U$ is dense in $G_{s^*}$. At the critical
point on the top level, for example, one can approach the origin
with $w=0$, $y=0$ and $\xi\ne0$.

The fiber $F^{-1}(P)$ is finite because $W'$ is compact and
$F$ is locally injective. Choose a relative neighborhood of
each point of the fiber so that the closures are pairwise
disjoint and each closure lies in a larger chart on which
$F$ is injective. By compactness, $F^{-1}(V)$ is contained
in the union of these neighborhoods for $V$ sufficiently
small. Since $V\cap\mathcal U$ is connected, its image under
$J$ lies in a single such neighborhood.

As $Q\to P$ within $V\cap\mathcal U$, every limit of $J(Q)$
lies in the closure of that neighborhood and maps to $P$.
Injectivity on the larger chart ensures that there is only
one such point. Define $J(P)$ to be this limit.

For any other point of $V\cap G_{s^*}$, density of $\mathcal U$
places its lifted value in the same closure. On
$V\cap G_{s^*}$ the extended map thus agrees with the continuous
inverse of the larger chart. Together with $J_0$ near
$\{\chi=0\}$, this proves continuity of the extension on all
of $G_{s^*}$. The lift equation extends by continuity.

\emph{Claim 4(a): the critical point.}
Suppose $P=(x_0,t)\in\Phi_{s^*}$ and let $z=J(P)$.
Since $\chi=1$ near $x_0$ and $s^*>0$, the inequality
involving $v_0$ is strict near $P$. Thus, in the slice
through $P$, the set $G_{s^*}$ is locally given by
$\{u\le0\}$, or equivalently by $\{|y|\le|\xi|\}$ in
Morse coordinates.

If $z$ were on the lateral boundary of $W'$, the slice
chart at $z$ would give a domain in $M$ whose smooth
boundary passes through $x_0$. By continuity of $J$,
the domain would contain $\{|y|\le|\xi|\}$ in a
neighborhood of $x_0$. Its tangent half-space in Morse coordinates
would therefore contain the entire cone. We notice that the argument here uses only that the cone is centrally
symmetric and spans $\mathbb R^n$. Since the cone
is invariant under $-\Id$, any linear functional
nonnegative on it must vanish on it. The cone spans
$\mathbb R^n$, so the functional must vanish identically.
This is impossible because the tangent half-space is
defined by a nonzero linear functional. Hence $z$ does not lie on the
lateral boundary.

\emph{Claim 4(b): the other points.}
Suppose that $J$ sends a point $(x,t)\in\Phi_{s^*}$ with
$\chi(x)>0$ and $x\ne x_0$ to a point $z$ on the lateral
boundary of $W'$. In the slice $M\times\{t\}$, the domain $U$
given by the chart of $W'$ at $z$ contains
$D=\{v_{s^*}\le t-t_*\}$ near $x$, and both domains have $x$
in their boundary. Here $v_0(x)>v_{s^*}(x)$, so the inequality
involving $v_0$ is inactive locally. This comparison takes
place in the regular horizontal slice, including when it is
the top slice.

The two boundaries are tangent and have the common inner
normal $\eta=-\nabla^M v_{s^*}/|\nabla^M v_{s^*}|$. In normal
coordinates at $x$ with last axis $\eta$, the two domains
are locally epigraphs. The graphing function of $\partial D$
lies above that of $\partial U$, and their difference has a
local minimum at $x$. Their Hessians thus give
\[
 A_{\partial D,\eta}\ge A_{\partial U,\eta}
\]
with our sign convention, and the latter has positive trace
by \eqref{section} for $\Sigma'$. On the other hand, the graph
of $t_*+v_{s^*}$ with the downward normal has $P_1>0$, and
the horizontal component of this normal is a positive
multiple of $\nabla^M v_{s^*}$, hence points in the direction
$-\eta$. By \eqref{section}, $A_{\partial D,-\eta}$ also has
positive trace. This contradicts
$A_{\partial D,-\eta}=-A_{\partial D,\eta}$.

\emph{Claim 5: the lift exists for all $s$.}
Every point of $G_{s^*}\setminus\Phi_0$ either belongs to
some $G_s$ with $s<s^*$ or lies on the new front with
$\chi>0$. In the first case, its lift avoids the lateral
boundary by admissibility on $G_s$. In the second case,
its lift avoids the lateral boundary by Claim~4. Thus the
extended lift is admissible.

Suppose $s^*<1$. The set $\mathcal C=J(G_{s^*})$ is compact
and $F$ is injective on it. The chart observation gives a
relative neighborhood $\mathcal N$ of $\mathcal C$ on which
$F$ is injective. For each point of $G_{s^*}\setminus\Phi_0$,
the chart at its lift contains a neighborhood of the point
relative to the top half-space, since the lift avoids the
lateral boundary. At points of $\Phi_0$, the charts along
the initial graph give neighborhoods relative to $L$.
Consequently, $F(\mathcal N)$ contains a relative
neighborhood of $G_{s^*}$ in $L$.

As $s\downarrow s^*$, the compact sets $G_s$ decrease to
$G_{s^*}$. Hence $G_s\subset F(\mathcal N)$ for all $s>s^*$
sufficiently close to $s^*$. The inverse of $F|_{\mathcal N}$
then defines a lift of $G_s$ that agrees with $J$ on
$G_{s^*}$.

Using the charts along the initial graph as in Claim~2,
choose a relative neighborhood $O$ of $\Phi_0$ in $L$
such that the inverse maps $O\setminus\Phi_0$ away from
the lateral boundary. If the inverse sent points of
$G_s\setminus O$ to the lateral boundary for values of $s$
arbitrarily close to $s^*$ from above, compactness would
give a limit point in $G_{s^*}\setminus O$. By continuity,
its lift would lie on the lateral boundary. Since
$\Phi_0\subset O$, this contradicts admissibility at $s^*$.

Thus the inverse is admissible on all of $G_s$ for $s>s^*$
sufficiently close to $s^*$, contrary to the definition of
$s^*$. Hence $s^*=1$. The extended lift $J$ on $G=G_1$ is
injective because $F\circ J$ is the inclusion.

\emph{Claim 6: removal of the lifted set.}
The set $J(G\setminus\Phi_1)$ is relatively open in $W'$.
Away from $\Phi_0$, the lift is given by a local inverse
and the removed side is described by the strict inequality
$t-t_*>u(x)$, relative to the top half-space when appropriate.
At points of $\Phi_0$, the anchor charts already impose
$t-t_*\le v_0(x)$, so the same strict inequality describes
the removed side there. Thus the retained space is compact.

Near the new front, the local image of the retained space
is the subgraph $t-t_*\le u(x)$ truncated at the top level.
This description also holds in the anchor charts where
$\chi=0$, because the two graphs agree there. These
descriptions apply on the lifted sheet. Since $J(G)$ is
compact and $F$ is injective on it, each chart can be
shrunk to exclude portions of the lifted set outside
that chart.

Where the new front meets the top slice, the two faces
are given by $t-t_*=u(x)$ and $t=t_*+\varepsilon$.
They meet transversely because $du\ne0$ at $u=\varepsilon$,
as $t_*+\varepsilon$ is a regular value of the original
height function. The retained space is therefore a
manifold with corners that carries the required immersion
and has the downward coorientation along the new graph.
This gives a filling of $\Sigma$ up to $t_*+\varepsilon$.

Finally, a component without boundary of the new top slice
would avoid both the new front and the retained part of the
old boundary. Near each of its points the old and new slices
would therefore coincide, making the component open in the
old slice. It is also closed there by compactness. It would
then be a component without boundary of the old slice,
contrary to \eqref{noclosed}. Thus \eqref{noclosed} is
preserved.
\end{proof}

\smallskip
\begin{proof}[Proof of existence in Theorem~\ref{B}]
By Lemma~\ref{morse-red}, we may assume that $t|_\Sigma$ is a Morse function with distinct critical values $t_1<\cdots<t_m$. Choose $r_0>0$ so that the intervals $[t_i-r_0,t_i+r_0]$ are disjoint and lie in $(a,b)$. Starting with the empty filling below $t_1$, apply Lemma~\ref{regular-step} to reach $t_1-r_0$. For each $i$, apply Lemma~\ref{crit-add} or Lemma~\ref{crit-remove}, according to the sign of $\nu$ at the critical point, to pass from $t_i-r_0$ to $t_i+\varepsilon_i$. Here $\varepsilon_i>0$ is chosen as in the critical-level construction. Apply Lemma~\ref{regular-step} between successive critical-level intervals to reach the next lower endpoint, and after the final critical level to reach any remaining regular level $\tau$ with $\max_\Sigma t<\tau<b$.

After the last critical value the sections of $\Sigma$ are empty, so $\partial\Omega^\tau=\emptyset$, and $\Omega^\tau=\emptyset$ by \eqref{noclosed}. Take the last regular level with $\max t<\tau<b$. Then $W=W^\tau$ is compact with $\partial W=\Sigma$. On each component of $W$ the maximum of $t\circ F$ is attained on the boundary, because $F$ is open in the interior. Since $\Sigma$ is connected, $W$ is connected. The lifting and gluing steps rely only on the product
coordinates and the fixed metric on the horizontal slices.
At the critical levels, the required inequalities follow
from \eqref{hesst-general} and \eqref{section}. The
construction therefore gives a connected filling for any
smooth positive lapse, without assuming vertical isometries.
\end{proof}

\subsection{Uniqueness of the strict filling}

We prove the uniqueness assertion of Theorem~\ref{B} separately from existence. The argument adapts the local covering completion in \cite[Section~3]{YYZ}. In a generalized cylinder one cannot use generic linear functions of all ambient coordinates; instead, we make a small perturbation of the immersion and then undo it on a common collar.

\begin{lemma}\label{generic-critical}
An immersion as in Theorem~\ref{B} can be approximated arbitrarily closely in $C^\infty$ by cooriented immersions with $P_1>0$, for which the height is Morse with distinct critical values and each height-critical point is the only preimage of its image.
\end{lemma}
\begin{proof}
First approximate the height as in the existence proof, without changing the horizontal projection. At each critical point $p$ of the resulting height let $c=t(p)$. Choose a precompact neighborhood $U$ of $p$ on which the horizontal projection is a diffeomorphism onto its image; this is possible since $df(T_p\Sigma)$ is horizontal. Choose a smaller neighborhood $V$ with closure in $U$. The projection of $t^{-1}(c)\setminus V$ is compact with empty interior in $M$: every point of this set is regular for height, and its projection comes from a smooth manifold of dimension $n-1$. Choose $q$ arbitrarily close to $\pi(p)$ outside this compact set. In a coordinate chart replace $\pi$ on $V$ by a small bump displacement taking $\pi(p)$ to $q$, keeping it unchanged outside $V$. Keep the height fixed. The projection on a smaller fixed coordinate neighborhood containing $\overline V$ remains injective for sufficiently small displacement (use a convex coordinate ball in the original projection chart and a derivative bound for the displacement). Thus $p$ is the only preimage of $(q,c)$. Choose the supports in disjoint height intervals around the distinct critical values, so these corrections do not affect the other critical images. Strict positivity is open in $C^2$, and all displacements may be made arbitrarily small in every fixed $C^k$ norm. A sequence of choices with $k\to\infty$ proves the claim.
\end{proof}

\begin{lemma}\label{band-unique}
Let $B\subset M$ be a simply connected coordinate neighborhood and $I=[a,b]\subset J$ a compact band with regular end heights. Suppose the lateral boundary over $B\times I$ consists of finitely many parametrized embedded branches, each of which bounds a closed exterior region $E_i\subset B\times I$ (the side opposite its prescribed inward normal). Assume each $E_i$ is connected and meets the lower face. Two proper local fillings over this band which have these same parametrized lateral branches and identified lower fillings are uniquely isomorphic over $B\times I$, relative to the lower and lateral identifications.
\end{lemma}
\begin{proof}
For each filling, attach a separate abstract copy of every $E_i$ along its own parametrized branch, irrespective of intersections of images of different exteriors. In each lateral chart this joins opposite half-neighborhoods, and at the regular end faces it joins the corresponding corners. The resulting map to $B\times I$ is a local diffeomorphism
in the category of manifolds with end faces. It is proper:
the inverse image of a compact set is the quotient of the
disjoint union of its compact inverse images in the filling
and in the finitely many added regions. If the completed
space is nonempty, its image is open and closed in the
connected band $B\times I$, so the map is a finite covering
of the band. By simple connectedness, each sheet maps
diffeomorphically onto $B\times I$. The empty completion is
allowed. The given lower identification extends by the identity on the added lower exterior pieces. It determines a unique isomorphism of the completed coverings, since each sheet meets the bottom in one copy of $B$. Each connected $E_i$ lies in one sheet, and it meets the bottom, so this isomorphism carries its entire copy pointwise onto the corresponding copy of $E_i$ in the other completion (within that sheet the map to the band is injective). For each added copy of $E_i$, remove all points of that
copy outside its attaching lateral branch, including any
such points on the lower and upper faces. The completed
covering isomorphism then restricts to the desired
isomorphism of the original fillings. Any competing map extends by the identity on the added pieces and must be the same covering isomorphism.
\end{proof}

\begin{proof}[Proof of uniqueness in Theorem~\ref{B}]
First impose the generic conditions of Lemma~\ref{generic-critical}. Fix an ambient point $(x,c)$. The fiber of the boundary immersion there is finite by compactness and local embeddedness. If it is empty, a small band neighborhood meets no lateral boundary. If all its preimages are regular for height, choose a common horizontal coordinate direction transverse to the horizontal tangent hyperplanes of all branches. This is possible since a finite union of proper hyperplanes does not exhaust $T_xM$. In a small product box $B\times[c-\eta,c+\eta]$ each branch is a graph in this coordinate over the remaining horizontal coordinates and height. Shrinking the other coordinates and the time interval ensures all graph values stay strictly between the two fixed faces in the chosen direction; compactness excludes additional branches. Each exterior is connected and meets every horizontal level, since its graph side has an entire common slab adjacent to one of those fixed faces.

If a critical preimage occurs, there is exactly one branch there by Lemma~\ref{generic-critical}. It is a horizontal graph $t=c+u(x)$ with nondegenerate critical point, and at that point the shape operator with inward normal $N=\pm\lambda^{-1}\partial_t$ is $\pm\lambda\Hess u$. Positivity of $P_1$ implies at least two positive principal curvatures: if there were at most one, the sum of the other $n-1$ would not be positive. The Morse lemma, with the sign chosen according to $N$, writes the exterior region as
\[
    Q(\xi,y)=|\xi|^2-|y|^2\ge \pm(t-c),
    \qquad \xi\in\R^k,\quad k\ge2.
\]
Choose $B=\{ |\xi|<\delta,\ |y|<\delta/2\}$ and $0<\eta<\delta^2/4$. At every height in the band, the displayed region is nonempty and path connected: moving $\xi$ radially to length $3\delta/4$ preserves the inequality (if $\xi=0$, first move outward in any direction); then contract $y$ to zero and join directions on the sphere of dimension $k-1$. The common set $|\xi|=3\delta/4,\ y=0$ is present at every height. Thus the full exterior is connected and meets the lower face. These choices also exclude all other branches by the uniqueness of the critical preimage and compactness. This proves the local hypotheses of Lemma~\ref{band-unique} around every ambient point and every height, with regular end heights chosen in the resulting neighborhoods.

Let $F_j:W_j\to X$, $j=1,2$, be two compact fillings. Their horizontal projections have a common compact containing set $K\subset M$. Choose heights $a_0<b_0$ in $J$ strictly outside the height range of $f$. Both fillings are empty below $\min_\Sigma t$ and above $\max_\Sigma t$, because $t\circ F_j$ has no interior critical point. For any fixed $c\in[a_0,b_0]$, finitely many of the above boxes cover $K$ and a common open time interval about $c$ can be chosen. Take a finite subdivision of $[a_0,b_0]$ with regular subdivision levels such that each closed subinterval lies in one such time interval. The preceding graph and Morse-region properties persist on subintervals, including those not centered at $c$.

Starting with the empty lower filling, apply Lemma~\ref{band-unique} over each box of a subdivision band. The local isomorphisms agree on overlaps. Let $U$ be a
connected component of the intersection of two horizontal
boxes, and let $C$ be a connected component of the
restriction of $W_1$ over $U\times I$. The agreement set
of the two isomorphisms is open and closed in $C$, by
local injectivity and continuity. If $C$ met neither the
lower face nor the lateral boundary, the restriction of
$F_1$ to $C$ would be a proper local diffeomorphism into
$U\times I$, also at points on the upper face. Properness
holds because $F_1$ is proper and $C$ is closed in the
restriction over $U\times I$. Its image would then be open
and closed in the connected band $U\times I$, hence would
contain the lower face, a contradiction. Thus $C$ meets
the lower face or the lateral boundary, where the
isomorphisms already agree by construction. The boxes cover all preimages, so the maps glue. Induction across subdivision bands gives a global diffeomorphism over $X$ with the prescribed boundary identification. At a common end face the smoothness of the glued map follows directly from the ambient local diffeomorphism charts.

For the original $f$, take a sufficiently close generic approximation $\widehat f$ from Lemma~\ref{generic-critical}. In each of two putative fillings choose the same small inward normal collar width $w$; both collars have the common map $E(x,r)=\exp_{f(x)}(rN(x))$. By the cutoff construction in Lemma~\ref{isotopy}, or its direct $C^1$ estimate for a small interpolation of the boundary maps, change each collar to the same parametrized immersed strip $\widehat E(x,r)$ agreeing with $E$ near $w$ and having boundary $\widehat f$. Leave the complements unchanged. The new fillings are isomorphic by the generic result. Their isomorphism fixes the corresponding parametrized strips: for each $x$, the two paths parametrized by $r$ are lifts of the same ambient path $\widehat E(x,r)$ with the same initial point under the isomorphism, and local injectivity gives uniqueness of such lifts. Therefore the isomorphism remains an isomorphism when both collar maps are restored to $E$. Finally, any two isomorphisms fixing the original boundary agree everywhere by the open-and-closed agreement argument on the connected filling. This proves uniqueness, without making an ambient embeddedness assumption.
\end{proof}

\section{Reflection and scalar curvature rigidity}\label{sec:alex}

Let $X=Y\times J$ with $J\subset\R$ an open interval, and let $\omega$ be the coordinate of $J$. We assume that the metric is $g_Y+\lambda^2d\omega^2$ with $\lambda>0$ a function on $Y$. Then, translations in $\omega$ and the reflections $R_a(y,\omega)=(y,2a-\omega)$ are isometries, where they are defined. We use three cases:
\begin{enumerate}[label=(\roman*)]
\item $X=(M\times\R,g_M+\lambda(x)^2dt^2)$ and $\omega=t$ (including the ordinary product);
\item $X=\HH^n\times\R$ and $\omega$ is the parameter of the translations along a geodesic $\gamma$ of $\HH^n$, so that $\{\omega=a\}$ are the vertical hyperplanes orthogonal to $\gamma$;
\item $X=D\times\R$ with $D$ an open hemisphere with pole $o$, and $\omega\in(-\pi/2,\pi/2)$ is the angle of the rotations along a geodesic $\gamma$ through $o$. The sets $\{\omega=a\}$ are again vertical, and they are totally geodesic.
\end{enumerate}

\begin{definition}\label{elliptic}
A hypersurface $\Sigma$ with unit normal $N$ satisfies an \emph{admissible equation} if $\mathcal F(x,N,A)=0$ on $\Sigma$, where $\mathcal F$ is smooth and invariant under the isometries of $X$ used above, and $A$ takes values in an open convex cone, invariant under conjugation, on which $\partial\mathcal F/\partial A$ is positive definite.
\end{definition}

The equations $\sigma_r=\mathrm{const}$ with $A\in\Gamma_r$, and $2\sigma_2-2c(n-1)|T|^2=\mathrm{const}$ with $A\in\Gamma_2$, are admissible, since $|T|^2=1-\ip N\dt^2$. If two solutions are tangent at a point with the same normal and one lies on one side of the other, then the difference of the local graph functions satisfies a linear elliptic equation near the point. Indeed, at the contact point the first derivatives agree and the cone is convex, so ellipticity holds along the segment joining the two $2$-jets, and it persists nearby. More explicitly, in these graph coordinates the nonnegative difference $w$ satisfies $a^{ij}w_{ij}+b^iw_i+dw=0$ with continuous bounded coefficients and a uniform positive ellipticity constant on a smaller neighborhood (by integration of the linearization over the compact jet segment). Even when $d$ has no sign, replacing it by $\min(d,0)$ gives an operator for which $Lw=-\max(d,0)w\le0$. The strong minimum principle and the Hopf boundary lemma \cite[Section~3.2]{GT} apply to $w\ge0$. At interior tangency $w=0$ at an interior point; at orthogonal boundary tangency $w=0$ and its first derivative vanishes at the contact point, contradicting the strict Hopf derivative unless $w$ vanishes identically nearby.

\begin{lemma}\label{lifted-arcs}
Let $F\colon W\to X$ be an immersed domain, let $Y$ be a complete vector field on $X$ with flow $\psi_s$, and put $L_Y=\max_{F(W)}|Y|$. For $p\in W$ and $\sigma\in\R$, a \emph{lifted arc} of $Y$ from $p$ over $[0,\sigma]$ (over $[\sigma,0]$ if $\sigma<0$) is a continuous curve $\gamma$ in $W$ defined on this interval, with $\gamma(0)=p$ and $F(\gamma(s))=\psi_s(F(p))$. Then:
\begin{enumerate}[label=(\arabic*)]
\item a lifted arc from $p$ over a given interval is unique, it is of class $C^1$, and $dF(\gamma')=Y\circ F\circ\gamma$;
\item if lifted arcs from $p$ exist over $[0,\sigma']$ for every $\sigma'$ with $0\le\sigma'<\sigma$ (respectively $\sigma<\sigma'\le0$), then one exists over $[0,\sigma]$;
\item if $p_k\to p$ in $W$, $\sigma_k\to\sigma\ne0$, and lifted arcs $\gamma_k$ from $p_k$ over $[0,\sigma_k]$ exist, then the lifted arc $\gamma$ from $p$ over $[0,\sigma]$ exists, and $\gamma_k(\tau\sigma_k)\to\gamma(\tau\sigma)$ uniformly in $\tau\in[0,1]$.
\end{enumerate}
No hypothesis on the position of the arcs relative to $\partial W$ is needed.
\end{lemma}
\begin{proof}
Since $F$ is an immersion between manifolds of the same dimension, $dF_q$ is an isomorphism at every $q\in W$, also at boundary points. Hence each $q\in W$ has a neighborhood $U$ in $W$ on which $F$ is injective (apply the inverse function theorem to a local extension of $F$ across the boundary), and $F|_U$ is a diffeomorphism onto a relatively open subset of its image.

(1) Let $\gamma_1,\gamma_2$ be lifted arcs from $p$ over the same interval $I$, and let $S=\{s\in I:\gamma_1(s)=\gamma_2(s)\}$. It is closed and contains $0$. If $s_0\in S$ and $U$ is a neighborhood of $\gamma_1(s_0)$ on which $F$ is injective, then $\gamma_1(s),\gamma_2(s)\in U$ for $s$ near $s_0$, and $F\circ\gamma_1=F\circ\gamma_2$ forces $\gamma_1=\gamma_2$ there. So $S$ is open in $I$, hence $S=I$. Locally $\gamma=(F|_U)^{-1}\circ\psi_s(F(p))$, which is $C^1$ with the stated derivative.

(2) Let $g=F^*g_X$ be the induced metric on the component of $W$ containing $p$, and let $d_g$ be its length distance. This component is compact, so $(W,d_g)$ is complete there. By (1) the $g$-speed of a lifted arc is $|Y\circ F\circ\gamma|\le L_Y$, hence $d_g(\gamma(s_1),\gamma(s_2))\le L_Y|s_1-s_2|$. By uniqueness the arcs over the intervals $[0,\sigma']$ fit together into one curve over $[0,\sigma)$. If $s_j\uparrow\sigma$, the points $\gamma(s_j)$ form a Cauchy sequence, so $\gamma(\sigma):=\lim\gamma(s_j)$ exists in $W$, the extended curve is continuous, and $F(\gamma(\sigma))=\lim\psi_{s_j}(F(p))=\psi_\sigma(F(p))$.

(3) Put $u_k(\tau)=\gamma_k(\tau\sigma_k)$, $\tau\in[0,1]$. By the Lipschitz bound in (2), each $u_k$ is $L_Y|\sigma_k|$-Lipschitz for $d_g$ on the component of $W$ containing its starting point. For $k$ large the points $p_k$ lie in the component of $p$, because the components of the compact manifold $W$ are open. The $u_k$ are equicontinuous with values in the compact set $W$, so by Arzel\`a--Ascoli a subsequence converges uniformly to a continuous $u\colon[0,1]\to W$ with $u(0)=p$ and
\[
F(u(\tau))=\lim F(u_k(\tau))=\lim\psi_{\tau\sigma_k}(F(p_k))=\psi_{\tau\sigma}(F(p)).
\]
Thus $\gamma(s)=u(s/\sigma)$ is a lifted arc from $p$ over $[0,\sigma]$. By (1) it does not depend on the subsequence, so the whole sequence converges.
\end{proof}
\begin{proposition}\label{reflection}
Let $F\colon W\to X$ be a compact connected immersed domain with connected boundary $\Sigma$ that satisfies an admissible equation with respect to the inner normal $N$. Then there are $a\in J$ and an isometric involution $\iota$ of $W$ with $F\circ\iota=R_a\circ F$. Moreover $\ip N{\partial_\omega}$ is negative, zero or positive at the points of $\Sigma$ where $\omega\circ F$ is greater than, equal to or less than $a$. Every maximal lifted flow segment in $W$ (allowing a single point at tangency) is symmetric about $\{\omega\circ F=a\}$.
\end{proposition}
\begin{proof}
Let $h=\omega\circ F$ and let $\varphi$ be the flow of the lift of $\partial_\omega$ to $W$, so $h$ increases at unit rate along it. Let $m=\max h$. For $b<m$ consider the property
\begin{itemize}
\item[$(P_b)$] for all $p\in\Sigma$ with $h(p)>b$, $\varphi_{-s}(p)$ is defined and lies in $\inter W$ for $0<s\le2(h(p)-b)$; and $\ip N{\partial_\omega}<0$ at the points of $\Sigma$ with $h\ge b$.
\end{itemize}
On the compact set $\{h=m\}\subset\Sigma$, $N$ is a negative multiple of $\partial_\omega$. By continuity this transversality persists in a boundary strip near the maximum. The backward flow enters the interior there for a uniform positive time, by compactness and the local flow-box charts at the boundary. Taking $2(m-b)$ smaller than that time gives $(P_b)$ for $b$ close to $m$. It fails for $b<(m+\min h)/2$. Let $a$ be the infimum of the $b$ such that $(P_{b'})$ holds for all $b'\in(b,m)$. If $h(p)>a$, $p\in\Sigma$, then $\varpi(p)=\varphi_{-2(h(p)-a)}(p)$ is defined, $F\circ\varpi=R_a\circ F$, and the open segment from $p$ to $\varpi(p)$ lies in $\inter W$. The same is true for $p\in\inter W$ with $h(p)>a$: the forward flow line of $p$ reaches $\Sigma$ at some $p'$, and the segment from $p'$ to $\varpi(p')$ contains the one from $p$ to $\varpi(p)$.

We claim that one of the following holds:
\begin{enumerate}[label=(\arabic*)]
\item there is $p\in\Sigma$ with $h(p)>a$ and $\varpi(p)\in\Sigma$;
\item there is $p\in\Sigma$ with $h(p)=a$ and $\ip N{\partial_\omega}=0$ at $p$.
\end{enumerate}
We first show that $\ip N{\partial_\omega}\le0$ on $\Sigma\cap\{h=a\}$. If $\ip N{\partial_\omega}>0$ at a point $z$ of this set, the forward flow line of $z$ enters $\inter W$ and first meets $\Sigma$ at some $p'$ with $h(p')>a$. By $(P_b)$ with $b\downarrow a$, $\varphi_{-s}(p')\in\inter W$ for $0<s<2(h(p')-a)$. For $s=h(p')-a$ this gives $z\in\inter W$, a contradiction. Suppose now that (2) fails. Then $\ip N{\partial_\omega}<0$ on $\Sigma\cap\{h\ge a\}$, and this persists for $h\ge b$ with $b$ close to $a$. There are $b_k\uparrow a$, $p_k\in\Sigma$ with $h(p_k)>b_k$, and $s_k\in(0,2(h(p_k)-b_k)]$ with $\varphi_{-s_k}(p_k)\in\Sigma$. Let $p_k\to p$ and $s_k\to s$. By Lemma~\ref{lifted-arcs}(3) with $Y=\partial_\omega$, the backward arc of $p$ over $[0,s]$ exists and ends at $\lim\varphi_{-s_k}(p_k)\in\Sigma$. By transversality at $p$, $s>0$. Hence $h(p)>a$ and $\varphi_{-s}(p)\in\Sigma$ with $s\le2(h(p)-a)$, so $s=2(h(p)-a)$ and (1) holds.

In case (1), $\varpi$ maps a relative neighborhood of $p$ in $W$ into $W$: for nearby points of height $>a$ their forward flow has a first endpoint on $\Sigma$ in the transverse upper cap, and the limiting segment property places the reflected point on or inside the filling. Locally the map is the ambient reflection expressed in the selected inverse charts. Thus near $\varpi(p)$ the hypersurface $\varpi(\Sigma)$ lies in $W$, is tangent to $\Sigma$ and has the same inner normal. Both satisfy the same admissible equation, and they coincide near $\varpi(p)$ by the interior maximum principle. In case (2), $T_p\Sigma$ contains $\partial_\omega$, and near $p$ the hypersurfaces $\varpi(\Sigma\cap\{h\ge a\})$ and $\Sigma\cap\{h\le a\}$ are graphs over a half ball of $T_p\Sigma$. They coincide by the boundary maximum principle. In both cases the set
\[
E=\{p\in\Sigma:h(p)>a,\ \varpi(p)\in\Sigma\}
\]
is nonempty. It is closed in $\Sigma_+=\Sigma\cap\{h>a\}$, and it is open by case (1). So it contains a component $C$ of $\Sigma_+$. At a point $z\in\bar C$ with $h(z)=a$ we have $\ip N{\partial_\omega}=0$, since otherwise $\varpi(p)\in\inter W$ for $p\in C$ near $z$. So $\partial_\omega$ is tangent to $\Sigma$ at $z$, $h|_\Sigma$ is regular at $z$, and $z$ has a neighborhood $\Sigma_0$ in $\Sigma$ such that $\Sigma_0\cap\{h>a\}$ and $\Sigma_0\cap\{h<a\}$ are connected. The first set is contained in $C$. As in case (2), the second one coincides near $z$ with the image of the first under $\varpi$. Hence $\bar C\cup\varpi(\bar C)$ contains a neighborhood of $z$ in $\Sigma$. At its points with $h\ne a$ this set is open in $\Sigma$, because $C$ and $\varpi(C)$ are. Thus $\bar C\cup\varpi(\bar C)$ is open and closed in $\Sigma$, and it is equal to $\Sigma$. In particular $\Sigma_+=C=E$, so $\varpi(p)\in\Sigma$ for every $p\in\Sigma$ with $h(p)>a$.

The sign of $\ip N{\partial_\omega}$ follows from $(P_b)$, $b>a$, and from symmetry. Finally, let $p\in\inter W$ and let $p'\in\Sigma$ be the first point of its forward flow line in $\Sigma$. Then $\ip N{\partial_\omega}\le0$ at $p'$, so $h(p')\ge a$. If $h(p')=a$, write $W$ near $p'$ as $\{x_1\ge\psi\}$, where $x_1$ is a coordinate in the direction of $N(p')$, independent of $\omega$, and $\psi$ depends on the other coordinates. The sign of $\ip N{\partial_\omega}$ shows that on the line through $p'$ the function $\psi$ has a strict minimum at $\omega=a$. So this line meets $W$ near $p'$ only at $p'$, which is impossible. Thus $h(p')>a$, and $p$ lies in the segment from $p'$ to $\varpi(p')$. So $W$ is the union of these segments and of $\Sigma\cap\{h=a\}$, and $\iota$ is the reflection of each segment, that is, $\iota(p)=\varphi_{-2(h(p)-a)}(p)$. This map is continuous, also at the points with $h=a$, where the flow time tends to zero, and $F\circ\iota=R_a\circ F$. Since $F$ is a local diffeomorphism, $\iota$ is locally the reflection $R_a$ composed with local inverses of $F$. So $\iota$ is a smooth isometry of $W$.
\end{proof}

\begin{figure}[htbp]
\centering
\begin{tikzpicture}[scale=1.25,>=Stealth]
\fill[teal!7] (-2.1,0) rectangle (2.1,2.2);
\draw[->] (-2.25,0)--(2.35,0) node[right]{$w$};
\draw[->] (0,-.2)--(0,2.35) node[above]{$z$};
\draw[gray,thick] (180:1.8) arc (180:0:1.8);
\draw[dashed,blue!70!black] (0,0)--(55:2.15) node[above right]{$\omega=b$};
\draw[dashed] (0,0)--(25:1.8);
\draw[dashed] (0,0)--(85:1.8);
\draw[very thick,teal!70!black,->] (25:1.8) arc (25:82:1.8);
\fill (25:1.8) circle (1.6pt) node[right]{$(w,z)$};
\fill (85:1.8) circle (1.6pt) node[above left]{$(w',z')$};
\draw[orange!80!black,thick,->] (25:1.8)--(85:1.8);
\node[orange!80!black,align=left] at (2.55,1.5) {$z'-z>0$};
\node[gray!80!black,below left] at (0,0) {fixed set};
\end{tikzpicture}
\caption{Angular reflection near the fixed set (two-dimensional rotation plane, with the other coordinates held fixed). A backward arc from $\omega>b>0$ to $2b-\omega$ gains horizontal hemisphere coordinate $z$. The ratio of the gain in $z$ to the absolute change in $w$ is $\tan b$ at the reflected endpoint. This controls the local graph $z=\psi(w,y,t)$ independently of distance to the axis.}
\label{fig:closed-rotation}
\end{figure}
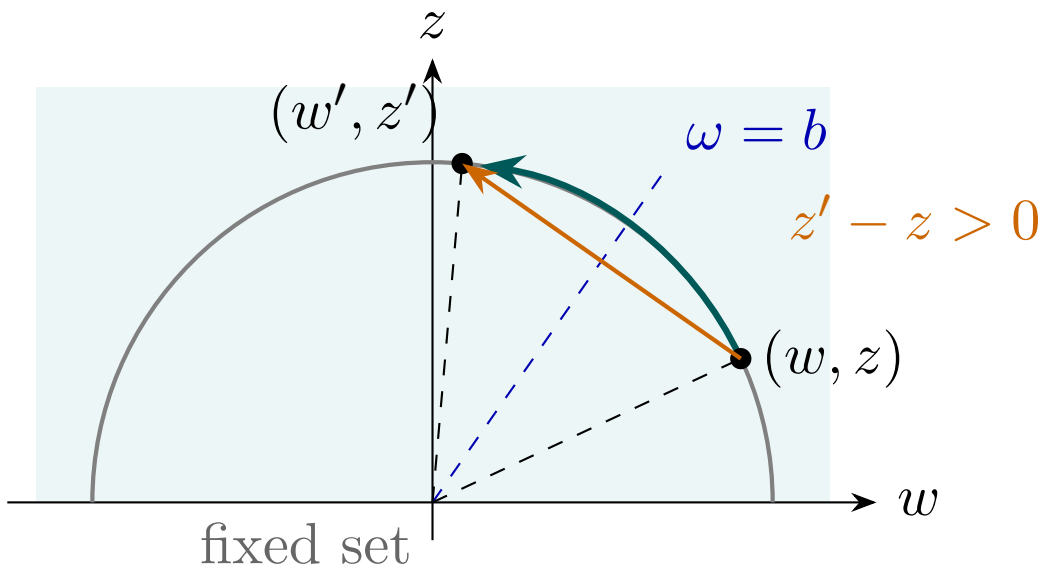

\begin{proposition}\label{closed-angular}
Let $F:W\to\Sp^n\times\R$ be a compact connected immersed domain with connected smooth boundary satisfying an admissible equation invariant under all product isometries, for its prescribed inward normal. Assume that the boundary projects into a closed hemisphere. There is a pole $o$ of a closed hemisphere containing the projection of $F(W)$ such that, at every boundary point whose horizontal coordinate $x$ differs from $o$,
\[
 N\in\operatorname{span}(\partial_\varrho,\dt),
 \qquad \langle N,\partial_\varrho\rangle<0,
 \quad \varrho=\operatorname{dist}_{\Sp^n}(o,x).
\]
\end{proposition}
\begin{proof}
\emph{Choice of pole.} The horizontal projection $K$ of $F(W)$ equals that of its boundary: from any interior point lift the vertical flow until it first meets the boundary, which happens in finite time by compactness and the strictly increasing height. Thus $K$ is compact, has nonempty interior, and lies in a closed hemisphere. Let
\[
 \mathcal P=\{v\in\Sp^n:\langle v,x\rangle\ge0\text{ for all }x\in K\},
 \qquad B=\int_K x\,dV_{\Sp^n}.
\]
For every $v\in\mathcal P$ one has $\langle v,B\rangle>0$, since the interior of $K$ cannot lie in its equator. Choose $o$ maximizing $\langle v,B\rangle$ over the compact set $\mathcal P$. This maximizer is unique: the normalized sum of two distinct maximizers belongs to $\mathcal P$ and strictly increases their positive value. (The two cannot be antipodal.) Every spherical isometry preserving $K$ therefore fixes $o$.

Fix any unit $e\perp o$. Write $z=\langle x,o\rangle$, $w=\langle x,e\rangle$, and $r=(z^2+w^2)^{1/2}$. On $r>0$, use the angle $\omega\in[-\pi/2,\pi/2]$ given by $z=r\cos\omega$, $w=r\sin\omega$. The angular vector field $V$ generates rotations in the $(o,e)$-plane, and its flow preserves $r$, the other horizontal coordinates and height. Off the fixed set $r=0$, the reflection $R_b$ takes $\omega$ to $2b-\omega$. At every point of $W$ over $z=0$, the point belongs to the boundary and its inward normal is $o$ (viewed as a unit horizontal tangent vector at $x$). Indeed a full-rank interior chart would enter $z<0$; on the boundary $z$ has a minimum and the inward direction must point into $z\ge0$.

\emph{Uniform control near the fixed set.} This is the additional step compared with Proposition~\ref{reflection}. At each preimage of $r=0$, local coordinates $(z,w,y,t)$ on the ambient product (with $y$ on the fixed sphere, and absent if $n=2$) express the corresponding chart of the filling as
\[
 z\ge\psi(w,y,t),\qquad \psi\ge0,\qquad d\psi=0\text{ at the fixed point}.
\]
For any $\eta\in(0,\pi/2)$ shrink these charts so that $|\psi_w|<\tfrac12\tan\eta$. By compactness of the fixed preimage set, the resulting finitely many charts have smaller relative neighborhoods covering it, in which sufficiently small angular circles remain in the ambient coordinate boxes throughout the rotation. More precisely, in these boxes $y,t$ stay constant and the change in $(z,w)$ is bounded by $2r$; the charts may be chosen with a fixed positive margin between the smaller and larger coordinate boxes. The inequalities below then keep the lifted arc on its original local sheet. If $\omega\ge b\ge\eta$ and $2b-\omega\le\omega'<\omega$ (with $\omega>b$ for a nontrivial arc), elementary trigonometry gives
\[
 z'-z=2r\sin\frac{\omega+\omega'}2\sin\frac{\omega-\omega'}2
 \ \ge\ \tan\eta\,|w'-w| ,
 \qquad z'-z>0 .
\]
Here $\eta\le(\omega+\omega')/2<\pi/2$. Since $z=\psi(w,y,t)$ at the initial boundary point and
$|\psi_w|\le \tfrac12\tan\eta$ in the chart, we obtain
\[
 z'-\psi(w',y,t)
 \ge z'-z-\tfrac12\tan\eta\,|w'-w|
 \ge \tfrac12(z'-z)>0.
\]
Thus a boundary point in a smaller chart with $r>0$ is carried strictly into the interior on the whole backward arc through its reflection: $z'-\psi(w',y,t)>0$. Also, at $\omega\ge b\ge\eta$, the derivative of $z-\psi$ in the forward direction is
\[
 -r\big(\sin\omega+\psi_w\cos\omega\big)<0 .
\]
Hence the sign of the normal along the upper cap is strict (Figure~\ref{fig:closed-rotation}). The conclusions are uniform for $b\ge\eta$ near the fixed set, on the abstract source; no ambient injectivity is assumed.

\emph{Moving the angle down to zero.}
For $0<b<\pi/2$ impose the property $(P_b)$ of
Proposition~\ref{reflection}, with $V$ as the flow field and only
points with $r>0$ considered. It holds for $b$ close to $\pi/2$.
Near the fixed set this follows from the preceding estimates.
Away from it, any contrary sequence of upper-cap points with
$b\to\pi/2$ has a limit with $\omega=\pi/2$. At that limit,
$N=o$ and $\langle N,V\rangle=-r<0$, so the local flow-box
argument gives the required inward arc for the vanishing
reflection time. If there are no such upper-cap points, the
property is vacuous.

Let $a$ be the infimum of the nonnegative levels above which
$(P_b)$ holds for every $b\in(a,\pi/2)$. Suppose $a>0$.
The uniform fixed-set estimate with $\eta=a/2$ ensures that
neither a loss of transversality nor a boundary contact along
a reflected arc for levels tending to $a$ can accumulate at
$r=0$. For a nonfixed boundary point $p$ with $\omega(p)>a$,
Lemma~\ref{lifted-arcs} gives the limiting backward arc of
length $2(\omega(p)-a)$. All its points strictly between the
initial and reflected endpoints are interior. Indeed, for
$b\in(a,\omega(p))$, property $(P_b)$ gives this for
$0<s\le2(\omega(p)-b)$, and the union over such $b$ covers
$0<s<2(\omega(p)-a)$.

We claim that $\langle N,V\rangle\le0$ at every nonfixed
boundary point $p$ with $\omega(p)=a$. If the pairing were
positive, the forward angular arc from $p$ would enter
$\inter W$. Along this arc $r$ remains positive and constant,
and the angle increases. The arc must first meet the boundary
at a point $p'$ with angle $\omega'>a$, at the latest when it
reaches $\omega=\pi/2$. Indeed, compactness and
Lemma~\ref{lifted-arcs} give a limiting point at that angle
if the arc stays interior until then, and a point projecting
to the equator cannot be interior because $F$ is open there
and its image is contained in the closed hemisphere.
Choose $b$ with $a<b<(\omega'+a)/2$. Since
$0<\omega'-a<2(\omega'-b)$, property $(P_b)$ at $p'$ puts
the point at backward time $\omega'-a$ in $\inter W$.
By uniqueness of the lifted arc, this point is $p$,
a contradiction.

If there is no orthogonal contact on $\omega=a$, the preceding
inequality is strict there. It is also strict at every
nonfixed point with $\omega>a$ by $(P_b)$ for $b>a$.
This transversality persists for levels just below $a$ by
compactness away from the fixed-set neighborhoods and by the
uniform estimate within them. A failure of $(P_b)$ for a
sequence of levels increasing to $a$ must then give backward
arcs with a boundary contact. Their limiting contact occurs
at a positive time by transversality at the initial point.
By Lemma~\ref{lifted-arcs} and the interior property of the
open limiting arc, the contact occurs at the reflected
endpoint of a point with $\omega>a$. Thus at $a$ there is
either such an endpoint contact or an orthogonal contact
on $\omega=a$.

The interior and boundary tangency principles, applied in
the lifted charts as in Proposition~\ref{reflection}, now
give a component $C$ of the nonfixed upper cap whose
reflected image lies in the boundary. The closure of $C$
cannot meet the fixed set, because the uniform estimate
there makes reflected endpoints strictly interior. At a
point of $\overline C$ on $\omega=a$, the pairing
$\langle N,V\rangle$ must vanish: strict negativity would
put the short reflected arcs of nearby points of $C$
strictly in the interior, including their endpoints.
Thus $V$ is tangent to the boundary at this point and
$d\omega(V)=1$, so the boundary meets $\omega=a$
transversely. The orthogonal boundary maximum principle
extends the coincidence across this intersection in the
same lifted chart. The reflected copy of $\overline C$ is defined by the
lifted angular flow in $W$. Since $\overline C$ avoids
the fixed set, the reflection time varies continuously
on $\overline C$. The reflected point therefore depends
continuously on its starting point, and tt $\omega=a$, the
reflection time is zero, and continuity there follows
from the uniform speed bound for the lifted arcs.

The union of $\overline C$ and its reflected copy is
open in $\Sigma$ by the preceding local argument and
closed there by compactness. Since $\Sigma$ is connected,
this union is the whole boundary.

In particular, $R_a$ preserves the horizontal projection $K$.
By the choice of $o$, it must fix $o$. But
$R_a o=\cos(2a)o+\sin(2a)e$, which is impossible for
$0<a<\pi/2$. Thus $a=0$.

Repeating with $-e$ gives the opposite sweep. It follows that $\langle N,V\rangle<0$ at every nonfixed boundary point with $\omega>0$, and $\langle N,V\rangle>0$ for $\omega<0$. At nonfixed boundary points with $\omega=0$ the pairing vanishes: if, for example, it were positive, the forward flow would enter the interior and reach the boundary at some positive angle (the lifted orbit has constant $r>0$ and cannot leave the closed hemisphere). For sufficiently small $b>0$, $(P_b)$ at that endpoint would put the original boundary point in the interior of its backward arc, a contradiction. The negative case uses the opposite sweep.

\emph{Radial normal.} At a point $x\ne o$ in the interior of the hemisphere, directions $e$ orthogonal to the meridional direction have $\omega=0$ and span the horizontal directions orthogonal to $\partial_\varrho$; their pairings with $N$ vanish. At an equatorial point the inward normal is already $o=-\partial_\varrho$. Finally, take $e$ in the meridional direction from $o$ to $x$: then $\omega=\varrho>0$ and $V=\partial_\varrho$ there. The strict upper-cap sign proves the displayed inequality, completing the proof.
\end{proof}

\begin{proposition}\label{rotational}
Let $X=\HH^n\times\R$ or $X=D\times\R$ with $D\subset\Sp^n$ a closed hemisphere, $n\ge2$. Let $F\colon W\to\Q_c^n\times\R$ be a compact connected immersed domain with connected boundary, image in $X$, $P_1>0$, and an admissible equation invariant under all product isometries. Then $F$ is an embedding, and there are a ball $B\subset\Q^n_c$, with center $o$, and $t_0\in\R$ such that, up to isometry,
\[
F(W)=\{(x,t):x\in\bar B,\ |t-t_0|\le\mathfrak u(x)\},
\]
where $\mathfrak u$ is a function of the distance to $o$, positive in $B$ and zero on $\partial B$.
\end{proposition}
\begin{proof}
For $c=1$, take the pole $o$ and the radial normal conclusion from Proposition~\ref{closed-angular}. For $c=-1$, the center $o$ of the smallest closed ball containing the horizontal projection $K$ of $F(W)$ exists by compactness. It is unique: two distinct centers in the hyperboloid model have normalized midpoint whose hyperbolic cosine of the distance to any point of $K$ is at most the old maximum divided by $\cosh(d(o_1,o_2)/2)>1$. Each Alexandrov reflection in a direction of a geodesic through $o$ preserves $K$ and hence fixes $o$, so its reflection parameter is zero. Directions perpendicular to the meridional direction at $x\ne o$ give normal orthogonality, and the meridional direction gives the strict inward sign. In both cases we have
\begin{equation}\label{radial}
 N\in\operatorname{span}(\partial_\varrho,\dt),\qquad
 \langle N,\partial_\varrho\rangle<0\quad\text{where }\varrho>0 .
\end{equation}
At a point over $o$, the same angular or hyperbolic directions give orthogonality to every horizontal vector: in the spherical case the angles there are zero for every $e$.

Apply now Proposition \ref{reflection} with $\omega=t$, and let $t_0$ be the corresponding value. The set $\Omega=\{t\circ F=t_0\}$ is a compact immersed domain of $\Q^n_c$. It is connected, since $W$ retracts onto it along the vertical segments. On $\partial\Omega\subset\Sigma$, $N$ is horizontal, so $N=-\partial_\varrho$ by \eqref{radial} (at a point of $\partial\Omega$ with $\varrho=0$, the sections $N\perp\partial_\omega$ for all $e$ would give $N=0$). The lift of $-\partial_\varrho$ points strictly into $\Omega$
along $\partial\Omega$. Hence a lifted inward radial arc,
once in the interior, cannot meet $\partial\Omega$ at a
positive radius: at a first boundary contact its velocity
would point strictly inward, which is incompatible with
arrival from the interior. Along the arc the radius decreases
at unit speed, and the arc has unit speed in the induced
metric. Its maximal forward time is therefore finite, and
compactness of $\Omega$ gives a limit point. If that point
had positive radius, it could not lie on $\partial\Omega$
by the same inward-pointing argument. A local inverse chart
would then extend the arc past its maximal time. Thus the
limit lies over $o$, in the interior of $\Omega$. So $\Omega$ is the union of the disjoint basins of the points over $o$. The basins are open, because the flow depends continuously on the initial point until it enters a small ball around a point over $o$ on which $F$ is invertible. Since $\Omega$ is connected, there is only one such point. Two points of $\Omega$ with the same image lie on lifts of the same radial segment starting at this point, so they coincide, and $F$ is injective on $\Omega$. The image is now an embedded domain containing $o$, and each ray from $o$ has a unique first boundary point: radial inward flow stays in the domain, so along each ray the intersection is an interval, and compactness gives its endpoint within the polar chart. The radial normal at that endpoint is transverse to the ray; hence the endpoint radius is a smooth function of the direction by the implicit function theorem. Since $N=-\partial_\varrho$ there, its directional derivatives are all zero. The sphere of directions $\Sp^{n-1}$ is connected for $n\ge2$, so this radius is constant and $F(\Omega)=\bar B$. For $c=1$, the radius is at most $\pi/2$ by confinement. Equality would make the horizontal boundary of $\Omega$ a totally geodesic equator, contradicting its strictly positive mean curvature by \eqref{section}. Hence its radius is strictly less than $\pi/2$. By Proposition \ref{reflection}, $F(W)$ has the stated form, $F$ is injective since each vertical segment of $W$ is determined by its midpoint in $\Omega$, and $\mathfrak u$ is radial by \eqref{radial}.
\end{proof}

\begin{proposition}\label{generalrigidity}
Let $X$ be as in Proposition~\ref{rotational}. Let $f:\Sigma^n\to X$ be a closed connected cooriented immersion satisfying an admissible equation invariant under the product isometries and $P_1>0$ for the chosen normal. Then $f$ is an embedding and its image is a rotational sphere.
\end{proposition}
\begin{proof}
Theorem~\ref{B} in the full product $\Q_c^n\times\R$ gives a compact connected immersed filling with this inner normal. Its horizontal projection agrees with that of the boundary by the vertical-flow argument in Proposition~\ref{closed-angular}, so the confinement is preserved. Apply Proposition~\ref{rotational}. Its two radial graphs join along the equatorial sphere; as the boundary of the region described there the image is a topological sphere.
\end{proof}

\subsection{Classification and radius estimate}\label{sec:proofs}

Let $n\ge2$, let $\Scal$ be constant, and put
\[
C=\tfrac12\left(\Scal-c\,n(n-1)\right)=\tfrac{n(n-1)}2(\kappa-c).
\]
By \eqref{gauss}, the hypersurface satisfies
\begin{equation}\label{eq:C}
\sigma_2=C+c(n-1)|T|^2 .
\end{equation}

\subsection*{The rotational spheres} Consider a hypersurface generated by a curve $(\varrho,t)$ in polar coordinates of $\Q^n_c$, and let $\theta$ be its angle with $\partial_\varrho$, so that $|T|=|\sin\theta|$. Put $\mathrm{tn}=\tan$ if $c=1$ and $\mathrm{tn}=\tanh$ if $c=-1$. With $S=\sin\theta$, the principal curvatures are $dS/d\varrho$ and $S/\mathrm{tn}(\varrho)$, the latter with multiplicity $n-1$. For $y=S^2$, \eqref{eq:C} becomes
\[
\frac{n-1}{2\,\mathrm{tn}}\,y'+\frac{(n-1)(n-2)}{2\,\mathrm{tn}^2}\,y=C+c(n-1)y .
\]
Set $\mathfrak f_c=\sin$ for $c=1$ and $\mathfrak f_c=\sinh$ for $c=-1$, so $\mathrm{tn}=\mathfrak f_c/\mathfrak f_c'$ and $\mathfrak f_c''=-c\mathfrak f_c$. Dividing by $(n-1)/(2\mathrm{tn})$ gives
\[
 y'+\left(\frac{n-2}{\mathrm{tn}}-2c\mathrm{tn}\right)y
 =n(\kappa-c)\mathrm{tn}.
\]
The integrating factor $\mu=\mathfrak f_c^{n-2}(\mathfrak f_c')^2$ yields
\[
 (\mu y)'=n(\kappa-c)\mathfrak f_c^{n-1}\mathfrak f_c',\qquad
 \mu y=(\kappa-c)\mathfrak f_c^n+C_0.
\]
Since $y\to0$ at the axis and $\mu$ is bounded there for $n\ge2$, $C_0=0$. Hence the unique regular solution is
\begin{equation}\label{profile}
y=(\kappa-c)\,\mathrm{tn}^2(\varrho).
\end{equation}
It reaches the value $1$ at some $\varrho_*$, with $y'(\varrho_*)>0$, exactly when $\kappa>c$ if $c=1$, and when $\kappa>0$ if $c=-1$, that is, when $\kappa>(c+1)/2$. Then $dt/d\varrho=\pm\sqrt{y/(1-y)}$ is integrable on $[0,\varrho_*]$, and the curve with its reflection generates a smooth embedded sphere $S_\kappa$ with positive principal curvatures. Let $\mathfrak f=\sin\varrho$ or $\sinh\varrho$ be the radius of the orbits and $\ell$ the arclength. From \eqref{profile},
\[
\left(\frac{d\mathfrak f}{d\ell}\right)^2=(1-c\,\mathfrak f^2)(1-y)=1-c\,\mathfrak f^2-(\kappa-c)\mathfrak f^2=1-\kappa\,\mathfrak f^2 .
\]
On the interior where $\mathfrak f'>0$ or $\mathfrak f'<0$ (derivatives here with respect to $\ell$), differentiation gives $\mathfrak f''=-\kappa\mathfrak f$, and by smoothness the identity extends across the equator. The radial and tangential sectional curvatures of $d\ell^2+\mathfrak f^2g_{\Sp^{n-1}}$ are respectively $-\mathfrak f''/\mathfrak f$ and $(1-(\mathfrak f')^2)/\mathfrak f^2$ (the latter when $n\ge3$). Both equal $\kappa$, including at the poles by continuity. Thus $S_\kappa$ has constant sectional curvature $\kappa$.

\begin{lemma}\label{closed-threshold}
Let $f:\Sigma^n\to\Sp^n\times\R$ be a closed connected immersion whose projection is contained in a closed hemisphere with pole $o$. If its scalar curvature is constant $n(n-1)\kappa$, then $\kappa>1$. Moreover, independently of the scalar curvature assumption, the immersion has a strictly elliptic point (all principal curvatures strictly positive for a local choice of normal).
\end{lemma}
\begin{proof}
Put $h=\langle x,o\rangle\ge0$ on $\Sigma$ and $m=\max_\Sigma t$. Every point of $\{t=m\}$ has $h>0$: otherwise $h$ has a minimum there with ambient gradient $o\ne0$, forcing the normal to be horizontal, whereas a height maximum forces the normal to be vertical. Choose an open neighborhood $U$ of the compact maximum set with closure in $\{h>0\}$; if the maximum set is all of $\Sigma$, take $U=\Sigma$. On its relative boundary, when nonempty, $t$ has maximum strictly less than $m$.

On $\{h>0\}$, define $v=-\log h$. In the spherical factor,
\[
 \Hess_M v=g_M+dv\otimes dv.
\]
Since $v$ is bounded on $\overline U$ and the height gap
on $\partial U$ is positive, for sufficiently small
$\varepsilon>0$ the function $t+\varepsilon v$ attains
its maximum on $\overline U$ at an interior point $p$.
Put $b=|\nabla_M v(p)|^2$ and $L=(1+\varepsilon^2 b)^{1/2}$.
At $p$, choose $N=-(\partial_t+\varepsilon\nabla_M v)/L$.
By \eqref{touch},
\[
 A\ge \frac{\varepsilon}{L}\Hess_M v|_{T\Sigma},
\]
where the ambient horizontal Hessian is restricted to
$T_p\Sigma$. Each tangent vector at $p$ has the form
$(X,-\varepsilon dv(X)\partial_t)$. Thus, with respect to
the induced metric, the restricted Hessian has eigenvalue
$1$ in the $n-1$ directions orthogonal to the gradient
and eigenvalue $(1+b)/(1+\varepsilon^2 b)$ in the gradient
direction. If $b=0$, all eigenvalues are $1$. In particular,
$A>0$, so $p$ is a strictly elliptic point. Also $|T|^2=\varepsilon^2 b/L^2$. Monotonicity of $\sigma_2$ on positive definite operators gives
\begin{align}
 \sigma_2-(n-1)|T|^2
 &\ge \frac{(n-1)\varepsilon^2}{L^2}
 \left[\frac{n-2}{2}+\frac{1+b}{1+\varepsilon^2 b}-b\right]\notag\\
 &=\frac{(n-1)\varepsilon^2}{L^2}
 \left[\frac{n-2}{2}+\frac{1-\varepsilon^2 b^2}{1+\varepsilon^2 b}\right]>0,
 \label{closed-barrier}
\end{align}
since $b$ is uniformly bounded on $\overline U$ and $\varepsilon$ can be taken small. For constant scalar curvature, \eqref{eq:C} with $c=1$ identifies the left-hand side with $n(n-1)(\kappa-1)/2$, proving strictness. The argument is local near the height-maximum set and does not use any filling, orientation or analyticity hypothesis.
\end{proof}

\begin{proposition}\label{radius}
Let $f$ be as in Theorem \ref{A}, $n\ge2$. Let $R$ be the maximum on $f(\Sigma)$ of the distance $\varrho$ in $\Q^n_c$ to a fixed point, which is the pole of $D$ if $c=1$. Then $R>0$ and
\[
\kappa\ge\frac1{\mathfrak f_c(R)^2},\qquad \mathfrak f_1=\sin,\quad \mathfrak f_{-1}=\sinh .
\]
Equality holds for the sphere $S_\kappa$ centered at the fixed point. The converse and a quantitative deficit identity are established in Corollary~\ref{radius-equality}, after the proof of Theorem~\ref{A}.
\end{proposition}
\begin{proof}
We have $R>0$ because $f(\Sigma)$ is not contained in a
vertical line. If $c=1$ and $R=\pi/2$, then
Lemma~\ref{closed-threshold} gives the stronger inequality
$\kappa>1$. In all other cases, choose $r>R$, with
$r<\pi/2$ when $c=1$, and set
\[
\kappa_r=c+\frac{1}{\mathrm{tn}^2(r)}
        =\frac{1}{\mathfrak f_c(r)^2}.
\]
By \eqref{profile}, the upper half of $S_{\kappa_r}$ is
a graph over $\{\varrho<r\}$, which contains the projection
of $f(\Sigma)$. We translate this graph downward from above
until it first touches $f(\Sigma)$. At the point of contact,
the tangent planes coincide, so the two hypersurfaces have
the same value of $|T|$. With respect to the downward normals,
we have $A_\Sigma\ge A_{S_{\kappa_r}}>0$. By \eqref{mono}
and \eqref{eq:C},
\[
0\le \sigma_2(\Sigma)-\sigma_2(S_{\kappa_r})
=\tfrac{n(n-1)}2(\kappa-\kappa_r).
\]
The desired inequality follows by letting $r\downarrow R$.
For $S_\kappa$, we have $y(R)=1$ in \eqref{profile}, which
gives equality.
\end{proof}

\subsection*{Proof of Theorem \ref{A}} \emph{Step 1: $\sigma_2>0$ on $\Sigma$.} By Lemma~\ref{closed-threshold} if $c=1$ and Proposition~\ref{radius} if $c=-1$, we have $\kappa>1$ and $\kappa>0$, respectively. If $c=1$, \eqref{eq:C} gives $\sigma_2\ge C>0$. If $c=-1$, then
\[
\sigma_2\ge C-(n-1)=(n-1)\left[\tfrac n2(\kappa+1)-1\right]>0,
\]
since $n\ge2$ and $\kappa>0$.

\emph{Step 2: filling.} Since $n^2H^2=|A|^2+2\sigma_2>0$, the mean curvature vector does not vanish. So $\Sigma$ is two-sided and we can choose $N$ with $H>0$. Then $A\in\Gamma_2$ on $\Sigma$ and $P_1>0$.

\emph{Step 3: conclusion.} Equation \eqref{eq:C} is admissible and invariant under all isometries of the product. By Proposition \ref{generalrigidity}, $f$ is an embedding, and $f(\Sigma)$ is generated by a curve which is a graph over $[0,\varrho_*]$ in each half. So $y=|T|^2$ is a function of $\varrho$ that satisfies the equation above. At the points of $\Sigma$ over $o$, the normal orthogonality established in Proposition \ref{rotational} holds for all horizontal directions. So $N=\pm\dt$ and $y\to0$ as $\varrho\to0$. It is given by \eqref{profile}, and $f(\Sigma)$ is congruent to $S_\kappa$. \qed

\begin{corollary}\label{radius-equality}
Under the hypotheses of Proposition~\ref{radius}, write $o$ for the prescribed center and $o_*$ for the horizontal center of the rotational sphere $f(\Sigma)$ given by Theorem~\ref{A}. Set $d=\operatorname{dist}_{\Q_c^n}(o,o_*)$ and let $\varrho_*$ denote its horizontal radius. Then
\begin{equation}\label{center-displacement}
R=\varrho_*+d,\qquad
\kappa=\frac{1}{\mathfrak f_c(\varrho_*)^2}.
\end{equation}
In particular, equality in Proposition~\ref{radius} holds if and only if $o=o_*$, that is, $f(\Sigma)$ is the rotational sphere $S_\kappa$ centered horizontally at the prescribed point (up to vertical translation).
\end{corollary}
\begin{proof}
By Theorem~\ref{A}, the projection is the geodesic ball of
radius $\varrho_*$ centered at $o_*$. At the equator,
\eqref{profile} gives
\[
1=(\kappa-c)\,\mathrm{tn}^2(\varrho_*),
\qquad
\kappa=\frac{1}{\mathfrak f_c(\varrho_*)^2}.
\]
The triangle inequality gives $R\le d+\varrho_*$. Equality
is attained by extending the geodesic segment from $o$ to
$o_*$ by a distance $\varrho_*$ beyond $o_*$. When $d=0$,
any radial direction from $o_*$ gives equality. In the
spherical case, $o_*$ lies in the interior of a ball
contained in the prescribed closed hemisphere, so
$d<\pi/2$. Since $\varrho_*<\pi/2$ as well, the extended
segment has length less than $\pi$ and is minimizing.
The strict monotonicity of $\mathfrak f_c$ on the relevant
radius interval gives the claimed equality characterization.
\end{proof}

\begin{corollary}\label{F}
Under the hypotheses of Theorem~\ref{A}, the total height is
\[
\mathcal H=
\begin{cases}
2\sqrt{\dfrac{\kappa+1}{\kappa}}\arctan\dfrac{1}{\sqrt\kappa},
 & c=-1,\\[5pt]
\sqrt{\dfrac{\kappa-1}{\kappa}}\log\dfrac{\sqrt\kappa+1}{\sqrt\kappa-1},
 & c=1.
\end{cases}
\]
In the spherical product there is a sharp universal bound
\[
\mathcal H\le 2\frac{\sqrt{1-x_0^2}}{x_0},
\]
where $x_0\in(0,1)$ is the unique solution of $x_0\operatorname{arctanh}x_0=1$. Equality holds precisely for the spheres of curvature $\kappa=x_0^{-2}$, up to ambient isometry.
\end{corollary}
\begin{proof}
The authors in \cite{AEGHeight} studied the two dimensional case. Here, Theorem~\ref{A} identifies every closed hypersurface in question, in any dimension $n\ge2$, with $S_\kappa$, so it suffices to integrate the meridian. On the increasing graph from a pole to the equator, $dt/d\varrho=\sqrt{y/(1-y)}$ by \eqref{profile}. The height from the pole to the equator is exactly $\mathcal H/2$ by reflection.

For $c=-1$, the equation $y(\varrho_*)=1$ gives $\sinh^2\varrho_*=1/\kappa$ and
\[
\begin{aligned}
\frac{\mathcal H}{2}
&=\sqrt{\kappa+1}\int_0^{\varrho_*}
\frac{\sinh\varrho\,d\varrho}{\sqrt{1-\kappa\sinh^2\varrho}}\\
&=\sqrt{\kappa+1}\int_1^{\sqrt{(\kappa+1)/\kappa}}
\frac{du}{\sqrt{\kappa+1-\kappa u^2}}
=\sqrt{\frac{\kappa+1}{\kappa}}\arctan\frac1{\sqrt\kappa},
\end{aligned}
\]
where $u=\cosh\varrho$ (the last equality uses the complementary angle in the arcsine primitive).

For $c=1$, $\sin^2\varrho_*=1/\kappa$, and substituting $u=\cos\varrho$ yields
\[
\begin{aligned}
\frac{\mathcal H}{2}
&=\sqrt{\kappa-1}\int_0^{\varrho_*}
\frac{\sin\varrho\,d\varrho}{\sqrt{1-\kappa\sin^2\varrho}}\\
&=\sqrt{\kappa-1}\int_{\sqrt{(\kappa-1)/\kappa}}^1
\frac{du}{\sqrt{\kappa u^2-(\kappa-1)}}\\
&=\sqrt{\frac{\kappa-1}{\kappa}}\operatorname{arcosh}
\sqrt{\frac{\kappa}{\kappa-1}}.
\end{aligned}
\]
Using $\operatorname{arcosh}(z)=\log(z+\sqrt{z^2-1})$, twice the last expression is precisely the logarithmic formula in the theorem. As a check, $\mathcal H\sim2/\sqrt\kappa$ as $\kappa\to\infty$, the height of a small geodesic sphere, and for $\kappa=4$ the formula gives $\tfrac{\sqrt3}{2}\log3=0.9514\ldots$, in agreement with numerical integration of $dt/d\varrho=\sqrt{y/(1-y)}$. The extra factor $2$ printed in \cite[Corollary~3.2]{AEGHeight} for $\epsilon=1$ would give twice these values.

In the spherical case put $x=\kappa^{-1/2}\in(0,1)$. Then
\[
\mathcal H(x)=2\sqrt{1-x^2}\operatorname{arctanh}x,
\qquad
\frac{d\mathcal H}{dx}=\frac{2(1-x\operatorname{arctanh}x)}{\sqrt{1-x^2}}.
\]
The function $x\operatorname{arctanh}x$ increases strictly from $0$ to $+\infty$, since its derivative is $\operatorname{arctanh}x+x/(1-x^2)>0$. The unique critical point $x_0$ is therefore the strict global maximum of the height. Both endpoint limits of $\mathcal H$ are zero, and substituting $\operatorname{arctanh}x_0=1/x_0$ gives the asserted sharp bound. The equality case follows from uniqueness of $x_0$ and of the rotational sphere at fixed $\kappa$.
\end{proof}

\section{Applications of the filling theorem}\label{sec:applications}

\subsection{Horizontal symmetry in static cylinders}
\begin{theorem}\label{E}
Let $n\ge2$ and let $X=(M^n\times\R,g_M+\lambda(x)^2dt^2)$ be a static cylinder with $\lambda>0$ smooth. Suppose that a closed connected cooriented immersed hypersurface satisfies $P_1>0$ and an admissible elliptic equation invariant under the horizontal reflections. Then it is symmetric about a horizontal slice. More precisely, it is a double vertical graph over the interior of a compact connected immersed domain in $M$, with the two graphs joined along its boundary. Embeddedness of the horizontal domain is not assumed or asserted. The conclusion applies, in particular, to constant $H_r$ with $A\in\Gamma_r$, $r\ge2$, and to constant scalar curvature with $P_1>0$.
\end{theorem}

\begin{proof}
Theorem~\ref{B} provides a compact connected immersed filling $F:W\to X$ with the prescribed inner normal. Apply Proposition~\ref{reflection} with $\omega=t$. It gives a level $t_0$ and an involution lifting the isometry $(x,t)\mapsto(x,2t_0-t)$. Every maximal lifted vertical segment is symmetric about this level; a segment at a boundary tangency is allowed to consist of one point.

Put $\Omega=(t\circ F)^{-1}(t_0)$. Since $d(t\circ F)$ never vanishes on the full tangent space of $W$, and $\partial_t$ is tangent to the lateral boundary on this level by the reflection proposition, $\Omega$ is a smooth compact manifold with boundary $\Omega\cap\Sigma$. Its projection to $M$ is an immersion of full rank. Moving along each lifted vertical segment to its midpoint defines a continuous retraction of $W$ onto $\Omega$: the flow time is just $t_0-t\circ F$, including the zero time at the midlevel. Thus $\Omega$ is connected. Every point of its interior lies on a nondegenerate segment whose upper and lower endpoints have strictly transverse boundary normal by Proposition~\ref{reflection}. Each endpoint depends smoothly on the midpoint by the implicit function theorem for the vertical flow. If $u$ is the positive upper endpoint height minus $t_0$, the boundary above $\inter\Omega$ is therefore given by two graphs of $t_0\pm u$ over the abstract immersed domain $\Omega$. At its boundary the segment degenerates; continuity of the endpoint height there follows from compactness (any limiting nondegenerate segment would give an interior midpoint), so $u=0$ on $\partial\Omega$. This establishes the graph statement without assuming that the immersion of $\Omega$ into $M$ is injective. By \eqref{section} its boundary is strictly mean convex.

For the examples of admissible equations in the statement, the equations $\sigma_r=\mathrm{const}$ are elliptic on $\Gamma_r$. The general Gauss identity for scalar curvature is
\(
\Scal_\Sigma=\overline{\Scal}-2\overline{\Ric}(N,N)+2\sigma_2.
\)
Here the first two ambient terms are independent of $A$ and invariant under ambient isometries acting on $(x,N)$. The derivative with respect to $A$ of the right-hand side is $2P_1$, which is positive definite on the open convex cone $\{A:P_1(A)>0\}$ (the map $A\mapsto P_1(A)$ is linear). Thus the stated constant scalar curvature equation is admissible there.
\end{proof}

\subsection{Constant higher-order mean curvature}
For embedded hypersurfaces in the hyperbolic product, see Elbert and Sa Earp \cite[Theorem~7.6]{ES}. The strictly convex immersed case in both products is covered by de Lima, Manfio and dos Santos \cite[Theorem~17]{LMS}. The case $r=n$ reduces to strict convexity once the shape operator is in $\Gamma_n$. For $n=r=2$, see Espinar, G\'alvez and Rosenberg \cite[Theorem~7.3]{EGR}. The main gain here is in the range $2\le r<n$, where the theorem applies without a convexity or embeddedness assumption.

\begin{theorem}\label{C}
Let $2\le r\le n$, and let $f\colon\Sigma^n\to X$ be a closed connected immersed hypersurface with $|H_r|$ constant, where $X=\HH^n\times\R$ or $X=D\times\R$ with $D$ a closed hemisphere of $\Sp^n$. Then $f$ is an embedding and $f(\Sigma)$ is a rotational sphere.
\end{theorem}

\begin{proof}
In the spherical case, Lemma~\ref{closed-threshold} supplies
a strictly elliptic point under closed hemispherical
confinement. In the hyperbolic case, the strictly convex
function $\phi=(\varrho^2+t^2)/2$ attains a positive maximum
on the compact hypersurface. Its ambient gradient is nonzero
at the maximum, so \eqref{touch} gives $A>0$ for the local
inward choice of normal. Hence $|\sigma_r|$ is a positive
constant.

Let $\tilde\Sigma\to\Sigma$ be the double cover of pairs
$(p,N)$, where $N$ is a unit normal at $p$. The cover carries
the tautological normal, its shape operator $A$, and the
continuous function $\sigma_r$. The deck involution
$\tau(p,N)=(p,-N)$ sends $A$ to $-A$. If $\Sigma$ were
one-sided, then $\tilde\Sigma$ would be connected. At the
lift of the elliptic point with $A>0$, we have $\sigma_r>0$.
Since $|\sigma_r|$ is a positive constant, $\sigma_r$ is
positive throughout $\tilde\Sigma$. By continuity, $A$
stays in the connected component $\Gamma_r$ of
$\{\sigma_r>0\}$ that contains $\Id$. In particular,
$\sigma_1>0$ on $\tilde\Sigma$. This contradicts
$\sigma_1\circ\tau=-\sigma_1$, so $\Sigma$ is two-sided.

For the global normal with $A>0$ at the elliptic point,
the same continuity argument shows that $\sigma_r$ is a
positive constant and that the curvature vector lies in
$\Gamma_r\subset\Gamma_2$ everywhere. In particular,
$P_1>0$. Applying Theorem~\ref{B} in the full product gives
an immersed filling. Lifting the vertical flow shows that
the filling and its boundary have the same horizontal
projection. Proposition~\ref{rotational} then gives the
conclusion.
\end{proof}

\section{Sharpness of the hypotheses}\label{sec:sharp}
\subsection{Obstruction under weak positivity}
\begin{proposition}\label{weak-cover}
Let $n\ge3$. There is a closed connected cooriented hypersurface in a complete simply connected generalized cylinder of nonnegative sectional curvature, with $P_1\ge0$, $\sigma_1>0$ and zero integral homology class, which has no compact immersed filling with its prescribed inward normal.
\end{proposition}
\begin{proof}
Take $M=\Sp^{n-1}\times\R$, $X=M\times\R=\Sp^{n-1}\times\R^2$ with the ordinary product metric. For $r>0$ and an integer $d\ge2$ consider
\[
 f_d(x,e^{i\theta})=(x,r\cos(d\theta),r\sin(d\theta)),
 \qquad (x,e^{i\theta})\in\Sp^{n-1}\times\Sp^1.
\]
The inward radial normal has shape eigenvalues $1/r,0,\ldots,0$. Thus $\sigma_1=1/r$ and the eigenvalues of $P_1$ are $0,1/r,\ldots,1/r$. The ambient space retracts onto $\Sp^{n-1}$, so $H_n(X;\mathbb Z)=0$. The image is the embedded boundary of $D=\Sp^{n-1}\times\overline B_r^2$, covered by $f_d$ with degree $d$.

Assume a compact immersed filling $F:W\to X$ exists. Its finite fiber cardinality is constant on each of the two connected components of $X\setminus\partial D$, by properness and local invertibility. On the unbounded exterior it is zero (the image is compact). At a boundary point the $d$ parametrized boundary preimages each contribute one local sheet on the inward side; any interior preimage would contribute one on the exterior side as well, which is impossible. Thus there are exactly $d$ sheets over $\inter D$ and no additional boundary preimages. Therefore, $F:W\to D$ is a proper local diffeomorphism of manifolds with boundary, hence a $d$-sheeted covering. But $D$ is simply connected, so $W$ is the disjoint union of $d$ copies of $D$, contradicting the connected prescribed boundary. All ambient assertions follow from the product metric and $n-1\ge2$.
\end{proof}

\subsection{The hemisphere condition cannot be dropped}\label{sec:hemi}

The following example shows that, in $\Sp^3\times\R$, neither $P_1>0$ nor ellipticity nor a prescribed constant scalar curvature above the slice value replaces the hemispherical confinement in Theorems~\ref{A} and \ref{C}. The general families, in all dimensions and over all focal submanifolds, are constructed in \cite{PartII}; here we give a self-contained proof for $n=3$.

\begin{proposition}\label{hemi-example}
Let $\delta\in\{0,1\}$, $b=1+2\delta$, and $C>0$. Put
\[
\varrho_*=\tfrac12\arccos\big((1+b/C)^{-2/b}\big)\in(0,\pi/4).
\]
There is a closed embedded hypersurface $\Sigma\subset\Sp^3\times\R$, diffeomorphic to $\Sp^1\times\Sp^2$ and invariant under $O(2)\times O(2)$, with a global unit normal $N$ such that:
\begin{enumerate}[label=(\roman*)]
\item $\sigma_2=C+2\delta|T|^2$. Hence $\Scal\equiv6+2C$ if $\delta=1$, and $H_2\equiv C/3$ if $\delta=0$;
\item $A\in\Gamma_2$, so $P_1>0$; moreover $A$ has a negative eigenvalue at every point of $\Sigma$ off the two axial circles $\{\varrho=0\}$, so $\Sigma$ is not convex;
\item the horizontal projection of $\Sigma$ is $\{(\cos\varrho\,\xi,\sin\varrho\,\zeta):0\le\varrho\le\varrho_*\}$, and it is not contained in any closed hemisphere of $\Sp^3$.
\end{enumerate}
In particular, the hemisphere hypothesis cannot be removed from Theorem~\ref{A} (take $\delta=1$) nor from Theorem~\ref{C} (take $\delta=0$, $r=2<n=3$).
\end{proposition}

\begin{proof}
Write points of $\Sp^3\subset\R^2\times\R^2$ as $(\cos\varrho\,e^{i\varphi},\sin\varrho\,e^{i\psi})$, $0\le\varrho\le\pi/2$, so that the metric of $\Sp^3\times\R$ is $d\varrho^2+\cos^2\varrho\,d\varphi^2+\sin^2\varrho\,d\psi^2+dt^2$. We first compute curvatures of an invariant hypersurface, then solve the resulting ODE, and then check smoothness, the sign conditions, and the projection.

\smallskip
\emph{Step 1: curvatures of invariant hypersurfaces.} Let $\ell\mapsto(\varrho(\ell),t(\ell))$ be a unit-speed regular curve in the strip $\{0<\varrho<\pi/2\}$ with unit tangent $\tau=(\cos\theta,-\sin\theta)$ in the basis $(\partial_\varrho,\dt)$, and let $\Sigma$ be the hypersurface generated by it under $O(2)\times O(2)$. Then
\[
N=-\sin\theta\,\partial_\varrho-\cos\theta\,\dt
\]
is a unit normal, and $\ip N\dt=-\cos\theta$, so $|T|^2=\sin^2\theta$. The plane $\{\varphi,\psi\ \text{const}\}$ is totally geodesic and flat with coordinates $(\varrho,t)$, so $N$ rotates with $\theta$ and $\bar\nabla_\tau N=-\theta_\ell\,\tau$, that is, $A\tau=\theta_\ell\,\tau$. For the unit orbit directions $e_\varphi=\partial_\varphi/\cos\varrho$ and $e_\psi=\partial_\psi/\sin\varrho$ we have $\bar\nabla_{e_\varphi}\partial_\varrho=-\tan\varrho\,e_\varphi$, $\bar\nabla_{e_\psi}\partial_\varrho=\cot\varrho\,e_\psi$ and $\bar\nabla\dt=0$, hence
\[
Ae_\varphi=-\sin\theta\tan\varrho\;e_\varphi,\qquad Ae_\psi=\sin\theta\cot\varrho\;e_\psi,\qquad A\tau=\theta_\ell\,\tau.
\]
Therefore, with $y=\sin^2\theta=|T|^2$,
\begin{equation}\label{hemi-sigma}
\sigma_1=\theta_\ell+2\sin\theta\cot2\varrho,\qquad
\sigma_2=2\theta_\ell\sin\theta\cot2\varrho-y,
\end{equation}
because $\cot\varrho-\tan\varrho=2\cot2\varrho$ and $-\tan\varrho\cot\varrho=-1$.

\smallskip
\emph{Step 2: the ODE.} Where $0<\theta<\pi/2$ the curve is a graph over $\varrho$ and $\varrho_\ell=\cos\theta$, so $y_\varrho=2\sin\theta\cos\theta\,\theta_\varrho=2\sin\theta\,\theta_\ell$. By \eqref{hemi-sigma}, $\sigma_2=\cot(2\varrho)\,y_\varrho-y$, and the equation $\sigma_2=C+2\delta y$ becomes
\begin{equation}\label{hemi-ode}
\cot(2\varrho)\,y_\varrho-b\,y=C,\qquad b=1+2\delta.
\end{equation}
Put $y=CY$. Then $Y_\varrho=(1+bY)\tan2\varrho$, and since $\frac d{d\varrho}(\cos2\varrho)^{-b/2}=b\tan2\varrho\,(\cos2\varrho)^{-b/2}$, the solution with $Y(0)=0$ is
\[
Y(\varrho)=\frac{(\cos2\varrho)^{-b/2}-1}{b},\qquad 0\le\varrho<\pi/4 .
\]
$Y$ is analytic and even, $Y=\varrho^2+O(\varrho^4)$, and $Y_\varrho=(1+bY)\tan2\varrho>0$ for $0<\varrho<\pi/4$. Moreover $Y\to\infty$ as $\varrho\uparrow\pi/4$. Hence there is a unique $\varrho_*\in(0,\pi/4)$ with $CY(\varrho_*)=1$; solving gives $\cos2\varrho_*=(1+b/C)^{-2/b}$. Let $S(\varrho)=\sqrt{CY(\varrho)}$. Then $0<S<1$ on $(0,\varrho_*)$, $S(\varrho_*)=1$, $S_\varrho=CY_\varrho/(2S)>0$ on $(0,\pi/4)$, and $S(\varrho)=\sqrt C\,\varrho\,(1+O(\varrho^2))$ is odd and analytic.

\smallskip
\emph{Step 3: the profile curve.} Since $S_\varrho>0$ on $[0,\pi/4)$, the inverse $\varrho=\varrho(S)$ is smooth and odd near $S=0$, and smooth in a neighborhood of $S=1$, including values $S>1$ (as $S$ is defined and increasing past $\varrho_*$). Hence $\varrho(S)$ is smooth on a neighborhood of $[0,1]$ with $\varrho_S>0$. Define, for $\theta\in[0,\pi]$,
\[
\varrho(\theta)=\varrho(\sin\theta),\qquad t(\theta)=-\int_0^\theta\sin s\;\varrho_S(\sin s)\,ds .
\]
The curve $\theta\mapsto(\varrho(\theta),t(\theta))$ is smooth, with derivative $\varrho_S(\sin\theta)\,(\cos\theta,-\sin\theta)\ne0$; thus it is regular with unit tangent $\tau=(\cos\theta,-\sin\theta)$, as in Step 1, and $\theta$ is its angle parameter. On $(0,\pi)$ the function $t$ is strictly decreasing, and $\varrho(\theta)$ is strictly increasing on $[0,\pi/2]$ and symmetric about $\pi/2$ (because $\sin(\pi-\theta)=\sin\theta$); also $t(\pi-\theta)-t(\pi/2)=-(t(\theta)-t(\pi/2))$, so the lower half is the mirror image of the upper half in the horizontal line through the point $\theta=\pi/2$, where $\varrho=\varrho_*$ and the tangent is vertical. The curve is therefore an embedded arc from $(0,t(0))$ to $(0,t(\pi))$, and it is, for $\theta\in(0,\pi/2)$, the graph $t=t(\varrho)$ with $dt/d\varrho=-S/\sqrt{1-S^2}$.

\smallskip
\emph{Step 4: the hypersurface is smooth, closed and embedded.} Let $\Sigma$ be generated by this arc. For $0<\theta<\pi$ the map $(\theta,\varphi,\psi)\mapsto(\cos\varrho(\theta)e^{i\varphi},\sin\varrho(\theta)e^{i\psi},t(\theta))$ is an injective immersion, since $0<\varrho<\pi/2$ there and the arc is regular and embedded. Near the axial circle $\{\varrho=0\}$ use the coordinates $(\xi,w)\mapsto(\sqrt{1-|w|^2}\,\xi,w)$, $\xi\in\Sp^1$, $w\in\R^2$, $|w|=\sin\varrho$. By Step 3, $dt/dS=-S\varrho_S(S)/\sqrt{1-S^2}$ is odd and analytic in $S$, so $t-t(0)$ is an analytic function of $S^2=y$; and $y$ is an analytic function of $\varrho^2$, and $\varrho^2=\arcsin^2|w|$ is an analytic function of $|w|^2$. Hence $\Sigma$ is near this circle the smooth graph $t=t(0)-G(|w|^2)$ over the normal disc. The same holds at the other axial circle, by the mirror symmetry of Step 3. Therefore $\Sigma$ is a smooth closed embedded hypersurface. Topologically it is the arc crossed with the $\psi$-circle, with the $\psi$-circle collapsed at both ends, that is, $\Sp^2$, crossed with the $\varphi$-circle: $\Sigma\cong\Sp^1\times\Sp^2$. The normal $N=-\sin\theta\,\partial_\varrho-\cos\theta\,\dt$ is globally defined and smooth, so $\Sigma$ is two-sided.

\smallskip
\emph{Step 5: curvature equation and sign conditions.} On the upper half $0<\theta<\pi/2$, the function $y=\sin^2\theta=S(\varrho)^2=CY(\varrho)$ solves \eqref{hemi-ode} by Step 2, so $\sigma_2=C+2\delta y$ there. The ambient isometry $(x,t)\mapsto(x,2t(\pi/2)-t)$ maps $\Sigma$ to itself (Step 3) and preserves $\sigma_2$ and $|T|^2$, so the equation holds on the lower half too, and by continuity on all of $\Sigma$. This proves (i): by the Gauss equation \eqref{gauss}, $\Scal=2\sigma_2+2(3-2y)=2C+6+4(\delta-1)y$, which equals $2C+6$ for $\delta=1$, and $\sigma_2=C$ means $H_2=C/3$ for $\delta=0$.

Next, $\theta_\ell=1/\ell_\theta=1/\varrho_S(\sin\theta)=S_\varrho>0$ for $0<\theta<\pi$, and $\sigma_2=C+2\delta y\ge C>0$. In \eqref{hemi-sigma}, $\sigma_1=\theta_\ell+2\sin\theta\cot2\varrho>0$ for $0<\theta<\pi$, since $\varrho<\pi/4$ gives $\cot2\varrho>0$ (for $\varrho=\varrho_*$ we use $\theta_\ell>0$). At the axial circles $\sigma_1=\theta_\ell+\sin\theta\cot\varrho-\sin\theta\tan\varrho\to\sqrt C+\sqrt C+0>0$, because $\sin\theta=S=\sqrt C\varrho(1+O(\varrho^2))$. Hence $\sigma_1>0$ and $\sigma_2>0$ everywhere, so $A\in\Gamma_2$ and $P_1>0$. At points with $0<\varrho\le\varrho_*$, including the equatorial orbit $\varrho=\varrho_*$ where $\sin\theta=1$, the eigenvalue $-\sin\theta\tan\varrho$ is negative. This proves (ii).

\smallskip
\emph{Step 6: the projection.} The horizontal projection is $K=\{(\cos\varrho\,\xi,\sin\varrho\,\zeta):0\le\varrho\le\varrho_*\}$. Suppose $K\subset\{x:\ip xv\ge0\}$ with $v=(v_1,v_2)\in\R^2\times\R^2$. The points $(\xi,0)$, $\xi\in\Sp^1$, belong to $K$, so $\ip\xi{v_1}\ge0$ for all $\xi$, which gives $v_1=0$. Then $|v_2|=1$ and, taking $\varrho=\varrho_*$ and $\zeta=-v_2$, we get $\ip{(\cos\varrho_*\xi,\sin\varrho_*\zeta)}v=-\sin\varrho_*<0$, a contradiction. This proves (iii).

Finally, $\Sigma$ is closed, connected, embedded, two-sided and has $\Scal$ constant $>6=n(n-1)$ (for $\delta=1$) or $H_2$ constant (for $\delta=0$), but it is not a sphere. Hence the conclusions of Theorems~\ref{A} and \ref{C} fail without hemispherical confinement.
\end{proof}

\begin{remark}
The hypersurfaces of Proposition~\ref{hemi-example} satisfy the hypotheses of Theorems~\ref{B} and \ref{E}, which need no confinement, and the filling of Theorem~\ref{B} is $\Sp^1\times\mathbb B^3$. What fails is only the conclusion of Theorems~\ref{A} and \ref{C}, whose proofs use the hemispherical confinement. As $C\downarrow0$ we have $\varrho_*\uparrow\pi/4$, and as $C\to\infty$, $\varrho_*\sim\sqrt{1/C}$.
\end{remark}

\section*{Funding}
H. Alencar and M. Batista were partially supported by the Brazilian National Council for Scientific and Technological Development -- CNPq, Brazil (grants 303118/2022-9 and 304381/2026-8, respectively), and by the Coordination for the Improvement of Higher Education Personnel -- CAPES, Brazil (Finance Code 001).

\section*{AI disclosure}

The authors used a generative AI tools (ChatGPT-6.2 and Claude-5) to assist with english language, organization of the exposition, figures, and discussion and checking of selected calculations. All mathematical statements, proofs, and computations were independently verified by the authors, and all references were checked against the original sources. The authors take full responsibility for the content of the manuscript.

\end{document}